\documentclass[reqno]{amsart}
\usepackage[a4paper]{geometry}
\usepackage{tikz,tikz-cd}
\usepackage{pdfrender}
\usepackage{graphicx}
\usetikzlibrary{external}
\newtheorem{thm}{Theorem}[section]
\newtheorem{lem}[thm]{Lemma}
\newtheorem{cor}[thm]{Corollary}
\newtheorem{prop}[thm]{Proposition}
\theoremstyle{definition}
\newtheorem{defn}[thm]{Definition}
\theoremstyle{remark}
\newtheorem{rem}[thm]{Remark}
\newtheorem{ex}[thm]{Example}
\numberwithin{equation}{section}
\usepackage{mathrsfs,amssymb}
\usepackage{hyperref}
\title[Non-commutative phase space transforms]{Non-commutative phase space transforms.\\A unifying approach.}
\author{Jens Wirth}
\address{Department of Mathematics, University of Stuttgart, Pfaffenwaldring 57, 70569 Stuttgart, Germany}
\email{jens.wirth@mathematik.uni-stuttgart.de}
\def\C{\mathbb C}
\def\R{\mathbb R}
\def\Z{\mathbb Z}
\def\N{\mathbb N}
\def\i{\mathrm i}
\def\d{\,\mathrm d}
\let\Re\relax\let\Im\relax
\DeclareMathOperator{\Re}{Re}\DeclareMathOperator{\Im}{Im}
\DeclareMathOperator{\SL}{SL}
\DeclareMathOperator{\SO}{SO}
\DeclareMathOperator{\trace}{trace}
\DeclareMathOperator{\spann}{span}
\DeclareMathOperator{\ran}{ran}
\DeclareMathOperator{\rank}{rank}
\DeclareMathOperator*{\esssup}{ess\,sup}
\let\longto\longrightarrow
\def\H{\mathcal H}
\def\bxi{{\boldsymbol\xi}}
\def\boeta{{\boldsymbol\eta}}
\def\bpi{{\boldsymbol\pi}}
\def\St{\operatorname{St}_{x_\circ}}
\def\spro#1#2{%
    {\textpdfrender{TextRenderingMode=FillStroke,LineWidth={0.7pt\relax}}{
	\left( 
 	\kern.5pt\relax
 	\textpdfrender{TextRenderingMode=Fill}{#1\,\boldsymbol,\,#2}
 	\kern.5pt\relax
 	\right)
    }}
}
\begin{document}
\begin{abstract}
In these notes we review some basic ideas of abstract harmonic analysis to better understand the structure of functions and invariant / equivariant operators on homogeneous spaces. We also propose some phase space transforms on rank one homogeneous spaces giving rise to associated function spaces. 

This is complemented by some explicit examples on spheres, the Euclidean spaces as homogeneous space of the group of rigid motions and the hyerbolic space.
\end{abstract}

\maketitle
%
%

\section{Introduction}

Phase space analysis has been a powerful tool to understand function spaces and operators on Euclidean space. The short-time Fourier transform together with its Moyal identity, localisation operators and modulation spaces are by now classical, see e.g.~\cite{Groechenig}. Function spaces defined in terms of integrable group representations are the subject of coorbit theory \cite{FeichtingerGroechenig}, see also \cite{Fuehr} for the abstract harmonic analysis behind continuous wavelet transforms. On groups, a non-commutative phase space $G\times\widehat G$ underlies the quantisation theories of \cite{RuzhanskyTurunen,RuzhanskyFischer}, and continuous Gabor transforms with operator-valued coefficients on $G\times\widehat G$ were introduced in \cite{GhaaniFarashahiKamyabiGol}. Fourier transforms on homogeneous spaces of compact groups are studied in \cite{GhaaniFarashahiGGD}.

Windowed transforms on homogeneous spaces have mostly been considered on the level of radial functions, i.e., for the associated hypergroups. Czaja and Gigante \cite{CzajaGigante} introduced a continuous Gabor transform for strong hypergroups, covering radial functions on $\R^d$ and zonal functions on compact two-point homogeneous spaces. Windowed Hankel transforms are studied in \cite{GhobberOmri,BaccarHamadiHerch}, windowed transforms on Chébli--Trimèche hypergroups in \cite{MaalaouiTrimeche} and in the Cherednik setting in \cite{HassiniTrimeche}; a Stockwell transform on Gelfand pairs is considered in \cite{DossehTodjroMensah}. In order to obtain an isometric transform, the modulations are usually modified, e.g.\ to $\mathcal M_sg = \mathcal H\big(\sqrt{\tau_s|\mathcal H g|^2}\big)$ in \cite{GhobberOmri,BaccarHamadiHerch} ($\mathcal H$ the Hankel transform, $\tau_s$ the generalised translation), or the translated windows are normalised as in \cite{HassiniTrimeche}. On spheres, position-frequency analysis goes back to Torrésani \cite{Torresani}, and localised spherical harmonic transforms are used in signal processing \cite{KhalidDurraniSadeghiKennedy}. A windowed Helgason--Fourier transform on Riemannian symmetric spaces is considered in \cite{ElKassimiBoujeddaineFahlaoui}.


Here we are interested in homogeneous spaces $X=G/K$ for which $(G,K)$ is a Gelfand pair. Translations on $X$ are given by the group action and modulations by multiplication with spherical functions. The resulting windowed transform $\mathscr W_\psi$ (Section~\ref{sec:phasespace}) is bounded and injective on $\mathrm L^2(X)$. In contrast to the Euclidean case, however, it does in general not satisfy a Moyal identity. Instead $\mathscr W_\psi^*\mathscr W_\psi$ is a spherical Fourier multiplier with an explicit symbol (Theorem~\ref{thm:weighted}). This explains why modulations by multiplication with spherical functions do not lead to isometric transforms, and thus why the modulations are modified in the hypergroup literature mentioned above.

If one localises first and applies the full Fourier transform afterwards, one obtains a vector-valued transform $\mathscr V_\psi$ which satisfies an exact Moyal identity (Section~\ref{sec:vector}). For the complex unit ball such a transform was studied by Ionescu-Tira \cite{IonescuTira}. There translations are given by Möbius transforms and modulations by the plane waves of the Helgason--Fourier transform, and based on the orthogonality relations the theory of modulation and coorbit spaces is developed, leading to atomic decompositions by Banach frames. The transform $\mathscr V_\psi$ is the natural extension of this construction to general Gelfand pairs. We include it here mainly to understand $\mathscr W_\psi$: the scalar transform is obtained from $\mathscr V_\psi$ by point evaluation in a reproducing kernel Hilbert space realisation of the representation spaces, and this explains what is lost in passing from $\mathscr V_\psi$ to $\mathscr W_\psi$.

\section{The abstract setting}
We start by fixing notation. Let for this $G$ (or to be precise the triple $(G,\cdot,1)$, but we will just write $G$ instead) be some locally compact group, which we assume to be separable (i.e., second countable), unimodular and of type~I. Typical examples include compact groups, but also groups like the Euclidean motion group or the group of Möbius transforms of the complex unit disk / upper half-plane.

We endow $G$ with its Haar measure. Thus for 
all compactly supported continuous functions $\varphi : G\to \C$ the identities
\begin{equation}
   	\int_G \varphi(hg) \d g =  \int_G \varphi(g) \d g =\int_G \varphi(gh) \d g
\end{equation}
and 
\begin{equation}   
	\int_G \varphi(g) \d g = \int_G \varphi(g^{-1}) \d g
\end{equation}
hold true. We also define the space $\mathrm L^1(G)$ as completion of compactly supported continuous functions on $G$ with respect to the $1$-norm
\begin{equation}
   \|\varphi\|_1= \int_G |\varphi(g)| \d g,
\end{equation}
which coincides with the usual $\mathrm L^1$-space of the Haar measure (considered as Radon measure on the group). For integrable functions $\varphi, \psi\in \mathrm L^1(G)$ we define their convolution
\begin{equation}
   (\varphi\star\psi)(g) = \int_G \varphi(h) \psi(h^{-1} g) \d h
\end{equation}
and the involution
\begin{equation}
    \varphi^\star(g) = \overline{\varphi(g^{-1})}.
\end{equation}
Both satisfy
\begin{equation}
    \|\varphi\star\psi\|_1 \le \|\varphi\|_1 \|\psi\|_1,\qquad \|\varphi^\star\|_1 = \|\varphi\|_1
\end{equation}
and with these operations $\mathrm L^1(G)$ becomes a Banach $*$-algebra. 

\subsection{The (left) regular representation}
We will consider the Hilbert space $\mathrm L^2(G)$ defined as completion of compactly supported continuous functions with respect to the $2$-norm
\begin{equation}
      \|\varphi\|_2= \bigg( \int_G |\varphi(g)|^2 \d g \bigg)^{1/2}
\end{equation}
and endowed with the corresponding inner product. Then the left regular representation 
\begin{equation} 
	G\ni g\longmapsto L_g \in \mathcal L(\mathrm L^2(G))
\end{equation} 
defined by
\begin{equation}
  	L_g \varphi = \varphi(g^{-1} \cdot) 
\end{equation}
for $\varphi\in\mathrm L^2(G)$ is clearly unitary, but in general not irreducible. As $G$ is assumed to be of type I this representation splits into a direct sum / integral of irreducible sub-representations. We recall this in connection with the group Fourier transform.

The similarly defined right regular representation
\begin{equation} 
	G\ni g\longmapsto R_g \in \mathcal L(\mathrm L^2(G)),\qquad R_g \varphi = \varphi(\cdot g),
\end{equation} 
is of minor interest to us in these notes. However, it might be useful to observe that both are commuting, $L_{g_1} R_{g_2} = R_{g_2} L_{g_1}$ for arbitrary $g_1,g_2\in G$.

\subsection{Irreducible representations and the group Fourier transform}
We denote by $\widehat G$ the set of equivalence classes of irreducible unitary representations. For simplicity of notation we also fix one of the representations per equivalence class. Thus each $\bxi\in \widehat G$ is given in terms of \emph{a Hilbert space} $\H_\bxi$ and \emph{a mapping}
\begin{equation}
    \bxi : G \longto \mathcal L(\H_\bxi)
\end{equation}
(also denoted by the same letter $\bxi$) assigning to each $g\in G$ a unitary operator $\bxi(g) : \H_\bxi \to \H_\bxi$ and satisfying
\begin{equation}
    \bxi(gh) = \bxi(g)\bxi(h), \qquad \bxi(g^{-1}) = \bxi(g)^{-1} = \bxi(g)^*
\end{equation}
together with the minimality condition
\begin{equation}
    \H_\bxi = \overline\spann\{ \bxi(g) v \mid g\in G \}
\end{equation} 
for each $v\in\H_\bxi\setminus\{0\}$. Irreducible representations give rise to the group Fourier transform. We define for $\varphi\in\mathrm L^1(G)$ 
\begin{equation}
   \widehat \varphi(\bxi) = \int_G \varphi(g) \bxi(g)^* \d g \in \mathcal L(\H_\bxi),
   \qquad \|\widehat\varphi(\bxi)\| \le \|\varphi\|_1.
\end{equation}
Then a straightforward calculation yields 
\begin{equation}
	\widehat{\varphi\star\psi}(\bxi) = \widehat\psi(\bxi)\widehat \varphi(\bxi)
\end{equation}
together with 
\begin{equation}  
 	\widehat{\varphi^\star}(\bxi) = \widehat\varphi(\bxi)^*.
\end{equation}
The latter also explains the choice of involution on $\mathrm L^1(G)$. Thus, for each fixed $\bxi\in\widehat G$ the mapping 
\begin{equation}
	\widehat{\cdot}(\bxi) : \mathrm L^1(G) \longto \mathcal L(\H_\bxi)
\end{equation}
is a $*$-antihomomorphism. 

The Fourier transform is then defined to be the mapping $\mathscr F$ assigning to each $\varphi\in\mathrm L^1(G)$ the map
\begin{equation}
   \mathscr F\varphi   :    \widehat G \ni \bxi \longmapsto \widehat\varphi(\bxi) \in \mathcal L(\H_\bxi).
\end{equation}
This transform is injective. If $\varphi\ne0$ there exists an $\bxi\in\widehat G$ such that $\widehat\varphi(\bxi)\ne0$; this is a direct consequence of the Gelfand--Raikov theorem.

\begin{thm}[Plancherel measure]
Assume $G$ is unimodular, separable and locally compact group of type I. Then there is a unique positive measure $\mu$ on the dual $\widehat G$ such that for every $\varphi\in\mathrm L^1(G)\cap\mathrm L^2(G)$ the identity
\begin{equation}
    \int_G |\varphi(g)|^2 \d g = \int_{\widehat G} \trace( \widehat\varphi(\bxi) \widehat\varphi(\bxi)^* ) \d\mu(\bxi) 
\end{equation}
holds true. In particular for $\mu$-almost every $\bxi\in\widehat G$ the operator $\widehat\varphi(\bxi)$ is Hilbert--Schmidt.
\end{thm}

This theorem is taken from \cite[Theorem 18.8.2]{Dixmier}. Here and in the following we tacitly assume that the representatives $\bxi$ are chosen such that $\bxi\mapsto\H_\bxi$ is a measurable field of Hilbert spaces and $\bxi\mapsto\bxi(g)$ a measurable field of operators, see \cite[Ch.~8]{Dixmier}; this is possible as $G$ is separable and of type~I. The theorem implies in particular that the Fourier transform $\mathscr F$ extends to a unitary mapping 
\begin{equation} 
	\mathscr F : \mathrm L^2(G) \longto \int^\oplus \H_\bxi\widehat\otimes\H_\bxi' \d\mu(\bxi) 
\end{equation}
to a direct integral of Hilbert spaces. Here and later on $\H_2\widehat\otimes\H_1' := \mathrm{HS}(\H_1\to \H_2)$ denotes the Hilbert space tensor product. The measure $\mu$ is called the \emph{Plancherel measure} (associated to the Haar measure) of $G$ and its support the \emph{reduced unitary dual} $\widehat G_r$. 

For completeness we also give the reconstruction formula 
\begin{equation}
   \varphi(g) = \int_{\widehat G_r} \trace( \bxi(g) \widehat\varphi(\bxi) ) \d\mu(\bxi)
\end{equation}
giving the element $\varphi\in\mathrm L^2(G)$ as weak integral in terms of its group Fourier transform. Note that in general this does not converge as Lebesgue integral in a pointwise sense and has to be understood in terms of approximating sequences. If $\varphi\in\mathrm L^1(G)$ and $\bxi\mapsto\|\widehat\varphi(\bxi)\|_{\rm tr}$ is $\mu$-integrable, the right-hand side is a continuous function which coincides with $\varphi$ almost everywhere, and with $\varphi(g)$ at every point $g$ at which $\varphi$ is continuous.

For the reader's convenience we sketch the argument. Denote the right-hand side by $F(g)$. It is bounded, and continuous by dominated convergence, as $|\trace(\bxi(g)\widehat\varphi(\bxi))|\le\|\widehat\varphi(\bxi)\|_{\rm tr}$ and $g\mapsto\bxi(g)$ is strongly continuous. Let $e_n\in\mathrm C_c(G)$ be an approximate identity with $e_n\ge0$ and $\|e_n\|_1=1$. Then $\varphi\star e_n\in\mathrm L^1(G)\cap\mathrm L^2(G)$, and the polarised Plancherel identity gives for all $\chi\in\mathrm C_c(G)$
\begin{equation}
	\int_G(\varphi\star e_n)(g)\,\overline{\chi(g)}\d g = \int_{\widehat G_r}\trace\big(\widehat{e_n}(\bxi)\,\widehat\varphi(\bxi)\,\widehat\chi(\bxi)^*\big)\d\mu(\bxi).
\end{equation}
As $n\to\infty$ the left-hand side tends to $\int_G\varphi\,\overline\chi\d g$. On the right-hand side $\widehat{e_n}(\bxi)\to\mathrm I$ strongly with $\|\widehat{e_n}(\bxi)\|\le1$, so the integrand converges to $\trace(\widehat\varphi(\bxi)\widehat\chi(\bxi)^*)$ for every $\bxi$, and it is dominated by $\|\widehat\varphi(\bxi)\|_{\rm tr}\|\chi\|_1$. Hence
\begin{equation}
	\int_G\varphi\,\overline\chi\d g=\int_{\widehat G_r}\trace\big(\widehat\varphi(\bxi)\widehat\chi(\bxi)^*\big)\d\mu(\bxi)=\int_G F\,\overline\chi\d g,
\end{equation}
where the last identity follows by Fubini from $\widehat\chi(\bxi)^*=\int_G\overline{\chi(g)}\,\bxi(g)\d g$. Thus $F=\varphi$ almost everywhere. If $\varphi$ is continuous at $g_0$, then $F(g_0)=\varphi(g_0)$, as every neighbourhood of $g_0$ has positive Haar measure and $F$ is continuous. Here and below, a function in $\mathrm L^1$ or $\mathrm L^2$ is called continuous at a point if it has a representative continuous at that point.

\subsection{Translations revisited}
For completeness we also look at the interaction between group translations and the Fourier transform. A simple calculation shows
\begin{equation}
    \widehat{L_g\varphi}(\bxi) = \int_G \varphi(g^{-1} h) \bxi(h)^* \d h = \int_G \varphi(h) \bxi(gh)^* \d h = \widehat\varphi(\bxi) \bxi(g)^* 
\end{equation}
together with
\begin{equation}
 \widehat{R_g\varphi}(\bxi) = \int_G \varphi(h g) \bxi(h)^* \d h = \int_G \varphi(h) \bxi(hg^{-1})^* \d h =\bxi(g) \widehat\varphi(\bxi).
\end{equation}
Note that right translations $R_g$ are left-invariant operators and that these act by multiplying Fourier coefficients on the left by operators. This is a general scheme, for completeness we mention the following corollary from Plancherel formula and Fourier inversion. 

\begin{cor}\label{cor:invariant}
Assume that an operator $A\in\mathcal L(\mathrm L^2(G))$ is left invariant, i.e. that $AL_g = L_g A$ for all $g\in G$. Then there exists a weakly measurable field of operators $\sigma_A(\bxi) : \H_\bxi \to \H_\bxi$, uniquely determined $\mu$-almost everywhere, such that 
\begin{equation}
     A \varphi(g)  =  \int_{\widehat G_r} \trace( \bxi(g) \sigma_A(\bxi) \widehat\varphi(\bxi) ) \d\mu(\bxi),
     \qquad\text{i.e.}\qquad \widehat{A\varphi}(\bxi) = \sigma_A(\bxi)\widehat\varphi(\bxi),
\end{equation}
holds true in a weak sense. Furthermore $\|A\| = \esssup_{\bxi\in\widehat G_r} \|\sigma_A(\bxi)\|$, the essential supremum taken with respect to $\mu$. Conversely, every essentially bounded measurable field $\sigma$ defines a left invariant bounded operator in this way.
\end{cor}

The proof is not a direct analogue of the Euclidean one. Under $\mathscr F$ the operators $L_g$ correspond to right multiplication by $\bxi(g)^*$ on $\H_\bxi\widehat\otimes\H_\bxi'$. By irreducibility the commutant of $\{\bxi(g)\}$ consists of scalars, and as $G$ is of type~I the Plancherel decomposition is a central decomposition. Hence the commutant of the left regular representation (the right von Neumann algebra) corresponds to decomposable operators acting by left multiplication, see \cite[Sect.~18.8]{Dixmier}.

\subsection{Homogeneous spaces}
Assume now that $G$ acts transitively on some locally compact Hausdorff space $X$, i.e., there is a continuous mapping
\begin{equation}
      G\times X \ni (g,x) \longmapsto g\bullet x\in X
\end{equation}
with $(g_1g_2)\bullet x = g_1\bullet(g_2\bullet x)$ and in particular $1\bullet x = x$.
Fixing a base point $x_\circ \in X$ we can define the
stabiliser subgroup
\begin{equation}
    \St = \{ g\in G \mid g\bullet x_\circ =  x_\circ \}
\end{equation}
and identify $X$ (as set) with the quotient $G/\St$. The stabiliser is a closed subgroup as $X$ is Hausdorff and the action is continuous. The resulting mapping $G/\St\to X$ is bijective by construction and continuous. As $G$ is $\sigma$-compact and $X$ is locally compact, a Baire category argument shows that it is also open and hence a homeomorphism, see e.g.~\cite[Ch.~II]{HelgasonDGS}. 

Of particular interest is the case when $\St$ is a compact group. In this case the space $X$ is easily endowed with an invariant measure. Observe for this that for any compactly supported continuous function $\varphi : X\to \C$ its canonical lifting $\tilde\varphi(g) := \varphi(g\bullet x_\circ)$ is also compactly supported and thus
\begin{equation}
     \int_X \varphi(x) \d x := \int_G \tilde\varphi(g) \d g = \int_G \varphi(g\bullet x_\circ) \d g
\end{equation}
well-defined. This measure is $G$-invariant as the invariance of the Haar measure implies that
\begin{equation}
   \int_X \varphi(h\bullet x) \d x = \int_G  \tilde\varphi(hg) \d g =   \int_G  \tilde\varphi(g) \d g =   \int_X \varphi(x) \d x
\end{equation}
holds true for all $h\in G$. We endow $X$ with this $G$-invariant measure. Throughout, the Haar measure of the compact group $\St$ is normalised to total mass one. We also note the identity
\begin{equation}\label{eq:inv-integral}
    \int_G f(g^{-1}\bullet y)\d g = \int_X f(x)\d x,\qquad y\in X,
\end{equation}
valid for $f\in\mathrm L^1(X)$; it follows by writing $y=h\bullet x_\circ$, substituting $g\mapsto hg$ and using the invariance of the Haar measure under inversion.

\subsection{Fourier transform on homogeneous spaces}
Let now $\varphi\in\mathrm L^1(X)$. Then its canonical lifting $\tilde\varphi$ to $G$ belongs to $\mathrm L^1(G)$. We define the Fourier transform of $\varphi$ as the Fourier transform of its canonical lifting. It satisfies for each $\bxi\in\widehat G$ and $k\in\St$
\begin{equation}
\begin{split}
    \widehat\varphi(\bxi) &= \int_G \varphi(g\bullet x_\circ) \bxi(g)^* \d g  =  \int_G \varphi((gk^{-1}) \bullet x_\circ) \bxi(gk^{-1})^* \d g
   = \int_G \varphi(g \bullet x_\circ) \bxi(gk^{-1})^* \d g   \\& = \bxi(k) \widehat\varphi(\bxi) 
   = \bigg( \int_{\St} \bxi(k)\d k \bigg)  \widehat\varphi(\bxi),
\end{split}
\end{equation}
where the integral on the last line is taken with respect to the normalised Haar measure on the compact group $\St$. Denoting this integral by
\begin{equation}
     P_\bxi :=  \int_{\St} \bxi(k)\d k \in \mathcal L(\H_\bxi),
\end{equation}
we see that $P_\bxi \ne0$ for all $\bxi$ with $\widehat\varphi(\bxi)\ne0$ (for some $\varphi$) and furthermore
\begin{equation}
     P_\bxi^*=  \int_{\St} \bxi(k)^* \d k  =  \int_{\St} \bxi(k^{-1})\d k = \int_{\St} \bxi(k)\d k= P_\bxi 
\end{equation}
together with
\begin{equation}
   \bxi(k') P_\bxi = \int_{\St} \bxi(k'k) \d k = \int_{\St} \bxi(k) \d k = P_\bxi
\end{equation}
such that also $P_\bxi^2 = P_\bxi$ and the operator $P_\bxi$ is an orthogonal projection. Its range consists of all $\St$-invariant vectors, $\ran P_\bxi=\{v\in\H_\bxi\mid \bxi(k)v=v\ \forall k\in\St\}$. Thus $\ran P_\bxi$ is a closed subspace of $\H_\bxi$ and $\ran\widehat\varphi(\bxi) \subseteq \ran P_\bxi$. If $P_\bxi=0$ for some $\bxi$, then the irreducible representation $\bxi$ is not visible from the homogeneous space $X$. We denote
the set of equivalence classes of \emph{visible representations} by
\begin{equation}
     \widehat G_X = \{ \bxi\in\widehat G_r \mid P_\bxi\ne0 \}.
\end{equation}
Identifying $\mathrm L^2(X)$ with the closed subspace of right $\St$-invariant functions in $\mathrm L^2(G)$ (by construction of the measure on $X$ this identification is isometric), the range of the Fourier transform is characterised as follows.

\begin{lem}\label{lem:range}
A function $\varphi\in\mathrm L^2(G)$ is right $\St$-invariant if and only if $\widehat\varphi(\bxi)=P_\bxi\widehat\varphi(\bxi)$ for $\mu$-almost all $\bxi\in\widehat G$. Consequently 
\begin{equation}
   \mathscr F : \mathrm L^2(X) \longto \int^\oplus_{\widehat G_X}  (\ran P_\bxi)  \widehat\otimes \H_\bxi'  \d\mu(\bxi)
\end{equation}
is unitary.
\end{lem}
\begin{proof}
Necessity was shown above for $\varphi\in\mathrm L^1\cap\mathrm L^2$ and follows in general by density. Conversely, if $\widehat\varphi(\bxi)=P_\bxi\widehat\varphi(\bxi)$, then by Section 2.3
$\widehat{R_k\varphi}(\bxi) = \bxi(k)\widehat\varphi(\bxi)=\bxi(k)P_\bxi\widehat\varphi(\bxi) = P_\bxi\widehat\varphi(\bxi)=\widehat\varphi(\bxi)$ for all $k\in\St$, and Plancherel's theorem gives $R_k\varphi=\varphi$. Surjectivity onto the direct integral follows as every element of the right-hand side is the Fourier transform of some $\varphi\in\mathrm L^2(G)$, which is right invariant by the first part.
\end{proof}

Of interest are only those $\bxi$ for which $P_\bxi\ne0$. For some interesting applications $\rank P_\bxi \le 1$ for all $\bxi\in\widehat G$. In this case we call $\St \subset G$ a \emph{massive} subgroup.  Then also 
\begin{equation} \widehat G_X = \{ \bxi\in\widehat G_r \mid \rank P_\bxi = 1\}.\end{equation}

\begin{rem}
In the literature a pair $(G,K)$ with $K$ compact and $\dim \ran P_\bxi\le 1$ for all $\bxi\in\widehat G$ is called a \emph{Gelfand pair}, see \cite{HelgasonGGA,vanDijk,Wolf}. For a Gelfand pair with compact $K$ the group $G$ is automatically unimodular, and the spherical Plancherel theorem (Godement theorem) holds without the type~I assumption. We keep the type~I assumption as it gives the operator-valued picture on $G$ used below.
\end{rem}

\subsection{Convolutions on homogeneous space}
Given two integrable functions $\varphi,\psi: X\to\C$ we can define their convolution in terms of their canonical liftings. This implies the convolution law
\begin{equation}
     \widehat{\varphi\star\psi}(\bxi) = \widehat\psi(\bxi)\widehat\varphi(\bxi),\qquad \bxi\in\widehat G,
\end{equation}
for their group Fourier transforms. Before giving a direct integral formula, we draw two conclusions from that. First, the convolution is again well-defined as function on $X$, \begin{equation} \varphi\star\psi : X\to\C. \end{equation} Second, the convolution does not use all information from $\psi$; only the restriction $\widehat \psi(\bxi)|_{\ran P_\bxi}$ plays a role. It remains to calculate the convolution. For every $k\in\St$ we have
\begin{equation}
\begin{split}
	(\varphi\star\psi) (g\bullet x_\circ) &= \int_G \varphi(h\bullet x_\circ) \psi(h^{-1} g \bullet x_\circ) \d h\\
	&=  \int_G \varphi(hk\bullet x_\circ) \psi(h^{-1} g\bullet x_\circ) \d h\\
	&=  \int_G \varphi(h\bullet x_\circ) \psi(k h^{-1} g \bullet x_\circ) \d h 
\end{split}
\end{equation}
and averaging the last line over $k\in\St$ yields 
\begin{equation}
	(\varphi\star\psi) (g\bullet x_\circ) = \int_G \varphi(h\bullet x_\circ)
	\psi_{\rm rad}(h^{-1} g) \d h .
\end{equation}
The first integral clearly is unchanged by replacing $g$ with $gk$ for $k\in\St$ and thus defines  a function on $X$. Therefore $\varphi\star\psi$ is well-defined. Furthermore, using that $\varphi(h\bullet x_\circ)=\varphi(hk\bullet x_\circ)$ substituting $h$ by $hk^{-1}$ yields the third line. The function
\begin{equation} 
\psi_{\rm rad}( g ) = \int_{\St} \psi(k g \bullet x_\circ) \d k
\end{equation}
is \emph{zonal} in the sense that it is constant on left \emph{and} right cosets of the stabiliser subgroup $\St$. It is the canonical lifting of the \emph{radial average}
\begin{equation}
    \psi^\natural(x) = \int_{\St}\psi(k\bullet x)\d k,\qquad x\in X,
\end{equation}
and the mapping $\psi \longmapsto \psi^\natural$ is the orthogonal projection of $\mathrm L^2(X)$ onto the subspace $\mathrm L^2_{\rm rad}(X)$ of zonal functions. In particular $\varphi\star\psi=\varphi\star\psi^\natural$, in accordance with $\widehat{\psi^\natural}(\bxi)=\widehat\psi(\bxi)P_\bxi$ which follows directly from $\widehat{L_k\psi}(\bxi)=\widehat\psi(\bxi)\bxi(k)^*$.

Convolutions can be used to characterise homogeneous spaces $X$ for which the stabiliser is a massive subgroup. A proof can be found in \cite{Lang}, see also \cite[Ch.~IV]{HelgasonGGA}, together with a further symmetry characterisation.

\begin{thm}\label{thm:massive}
The following statements are equivalent:
\begin{enumerate}
\item $\St \subset G$ is massive, i.e., $\rank P_\bxi \le 1$ for all $\bxi\in\widehat G$;
\item the convolution subalgebra 
\begin{equation}
     \mathrm L^1_{\rm rad} (X) = \{ \varphi\in\mathrm L^1(X) \mid \forall_{k\in\St} \quad \varphi(k\bullet x) = \varphi(x) \;\;  \text{for a.e. $x\in X$} \}
\end{equation}
is commutative.
\end{enumerate}
\end{thm}

Note that $\mathrm L^1_{\rm rad}(X)$ is identified via canonical lifting with the algebra $\mathrm L^1(\St\!\backslash G/\St)$ of bi-invariant integrable functions. The symmetry characterisation alluded to above is \emph{Gelfand's criterion}, if $g^{-1}\in \St g\,\St$ for all $g\in G$, then $\mathrm L^1_{\rm rad}(X)$ is commutative. We call such pairs \emph{symmetric}; all examples in Sections~\ref{sec:spheres}--\ref{sec:disk} are of this type.

\subsection{Fourier transform revisited}
We assume now that $\St$ is massive and fix for each $\bxi\in\widehat G_X$ one normalised element of $u_\bxi \in \ran P_\bxi$, such that $\bxi\mapsto u_\bxi$ is measurable; $u_\bxi$ is unique up to a phase factor. This allows to write the Fourier transform of $\varphi\in\mathrm L^1(X)$ as
\begin{equation}
\widehat \varphi(\bxi) = u_\bxi \otimes w_\bxi^\varphi,\qquad \text{such that} \quad
    \widehat \varphi(\bxi) v = \langle w_\bxi^\varphi, v\rangle  u_\bxi, \qquad v\in \H_\bxi
\end{equation}
with a linear functional $w_\bxi^\varphi\in\H_\bxi'$ depending linearly on $\varphi$. Note that $\|w_\bxi^\varphi\|_{\H_\bxi'} = \|\widehat\varphi(\bxi)\|_{\rm HS}$. This rewrites the Fourier transform as a mapping
\begin{equation}
   \mathrm L^1(X)\ni \varphi \longmapsto \widehat\varphi(\cdot) \longmapsto w_{(\cdot)}^\varphi \in \H_\bxi'. 
\end{equation}
Using the Plancherel measure on $\widehat G$ we obtain that this map extends from $\mathrm L^1(X)\cap \mathrm L^2(X)$ to a unitary operator 
\begin{equation}
   \mathrm L^2(X) \longrightarrow \int^\oplus_{\widehat G_X}  \H_\bxi'  \d\mu(\bxi)
\end{equation}
with
\begin{equation}
    \int_X |\varphi(x)|^2 \d x = \int_{\widehat G_X} \| w_\bxi^\varphi\|_{\H_\bxi'}^2 \d\mu(\bxi).  
\end{equation} 
The inverse transform is given by the adjoint. Thus we can reconstruct $\varphi$ from $\bxi\mapsto w_\bxi^\varphi$ in terms of the weak integral
\begin{equation}
\begin{split}
   \varphi(g\bullet x_\circ) &= \int_{\widehat G_X} \trace(\bxi(g) \widehat \varphi(\bxi) ) \d\mu(\bxi) = \int_{\widehat G_X} \trace( v\mapsto \langle w_\bxi^\varphi, v\rangle \bxi(g) u_\bxi ) \d\mu(\bxi) \\
   &=\int_{\widehat G_X}  \langle w_\bxi^\varphi, \bxi(g) u_\bxi\rangle   \d\mu(\bxi),
\end{split}
\end{equation}
where in the last step we just used an orthonormal basis of $\H_\bxi$ starting with $\bxi(g)u_\bxi$ to calculate the trace. Furthermore,
\begin{equation}
    g\bullet x_\circ \longmapsto  \langle w_\bxi^\varphi, \bxi(g) u_\bxi\rangle 
\end{equation}
defines a continuous function on $X$, the continuity following from the strong continuity of the representation $g \mapsto \bxi(g)\in\mathcal L(\H_\bxi)$. The Fourier transform thus decomposes $\varphi\in\mathrm L^2(X)$ into an integral over a family of continuous functions on $X$ parameterised by $\bxi\in\widehat G_X$.

\subsection{Realisation of $\H_\bxi$ in terms of functions}\label{sec:rkhs}
We can turn things around by directly realising $\H_\bxi$ in terms of functions on $X$ and characterising $\ran P_\bxi\subset \H_\bxi$ using a normalised \emph{spherical} function $X\to\C$. We give the construction explicitly. Note first, that for $k\in\St$
and $v\in\ran P_\bxi$ we get $\bxi(k)v=v$, in particular $\bxi(k)u_\bxi=u_\bxi$, such that 
\begin{equation}
 \spro{u_\bxi}{\bxi(gk) u_\bxi}_{\H_\bxi} =  \spro{u_\bxi}{\bxi(g)  \bxi(k) u_\bxi}_{\H_\bxi} =  \spro{u_\bxi}{\bxi(g) u_\bxi}_{\H_\bxi}
\end{equation}
defines a continuous function 
\begin{equation}
  \Phi_\bxi : X \longto \C,\qquad\quad   \Phi_\bxi(x) = \spro{u_\bxi}{\bxi(g) u_\bxi}_{\H_\bxi}= \spro{\bxi(g)^*u_\bxi}{ u_\bxi}_{\H_\bxi}, \quad x=g\bullet x_\circ,
\end{equation}
on $X \simeq G/\St$. It does not depend on the choice of the phase of $u_\bxi$. As $u_\bxi$ is assumed to be normalised, this function satisfies 
\begin{equation}
   |\Phi_\bxi (x) | \le 1\qquad\text{together with}\qquad \Phi_\bxi(x_\circ)=1
\end{equation}
and 
\begin{equation}\label{eq:Phi-inverse}
	\Phi_\bxi(g^{-1}\bullet x_\circ) = \overline{\Phi_\bxi(g\bullet x_\circ)}.
\end{equation}
The function $\Phi_\bxi$ is by construction zonal as
\begin{equation}
  \Phi_\bxi(k\bullet x) = \spro{u_\bxi}{\bxi(kg) u_\bxi}_{\H_\bxi} =\spro{\bxi(k^{-1})u_\bxi}{\bxi(g) u_\bxi}_{\H_\bxi} =\spro{u_\bxi}{\bxi(g) u_\bxi}_{\H_\bxi} = \Phi_\bxi (x) 
\end{equation}
for all $x=g\bullet x_\circ \in X$ and $k\in\St$. It is of positive type: the kernel
\begin{equation}
	\mathbf K_\bxi(x,y) := \Phi_\bxi(g_y^{-1}g_x\bullet x_\circ) = \spro{\bxi(g_y)u_\bxi}{\bxi(g_x)u_\bxi}_{\H_\bxi},\qquad x=g_x\bullet x_\circ,\; y=g_y\bullet x_\circ,
\end{equation}
is well-defined on $X\times X$ (by bi-invariance of $\Phi_\bxi$ lifted to $G$), Hermitian by \eqref{eq:Phi-inverse} and
\begin{equation}
\begin{split}
    \iint \varphi(g) \Phi_\bxi((h^{-1}g) \bullet x_\circ) \overline{\varphi(h)} \d g\d h
   &= \iint \varphi(g) \spro{\bxi(h) u_\bxi}{\bxi(g)u_\bxi}_{\H_\bxi} \overline{\varphi(h)} \d g\d h\\
   &=\spro{\int \overline{\varphi(h)} \bxi(h) u_\bxi \d h}{\int \overline{\varphi(g)} \bxi(g) u_\bxi \d g}_{\H_\bxi}\\
   &= \| \widehat\varphi(\bxi)^* u_\bxi \|_{\H_\bxi}^2  \ge 0
\end{split}
\end{equation}
for arbitrary $\varphi\in\mathrm L^1(G)$; if $\varphi$ is right $\St$-invariant, i.e.\ a function on $X$, the right-hand side equals $\| w_\bxi^\varphi\|_{\H_\bxi'}^2$. By continuity it also satisfies 
\begin{equation}
	\sum_{i,j=1}^N \overline{c_i} c_j \mathbf K_\bxi(x_i,x_j) = \Big\| \sum_{j=1}^N c_j\bxi(g_{x_j}) u_\bxi\Big\|_{\H_\bxi}^2\ge 0
\end{equation}
for all $x_1,\ldots,x_N\in X$ and $c_1,\ldots,c_N\in\C$. Therefore, by the Moore--Aronszajn theorem, there is a reproducing kernel Hilbert space $\tilde\H_\bxi$ of functions on $X$ with kernel $\mathbf K_\bxi$. It is given as the completion of 
\begin{equation}
    \spann\{ L_g \Phi_\bxi \mid g\in G\}  \subset \mathrm C(X)
\end{equation}
with respect to the inner product induced from
\begin{equation}
    \spro{L_{g_1} \Phi_\bxi}{L_{g_2} \Phi_\bxi}_\bxi := \Phi_\bxi( g_1^{-1} g_2\bullet x_\circ)
\end{equation}
satisfying $\| L_g\Phi_\bxi\|_\bxi^2 = \Phi_\bxi(x_\circ)=1$ and the reproducing property $f(g\bullet x_\circ) = \spro{f}{L_g\Phi_\bxi}_\bxi$. We claim that 
\begin{equation}
   \H_\bxi \ni \bxi(g)u_\bxi  \longmapsto  L_g\Phi_\bxi \in \tilde\H_\bxi
\end{equation}
induces an isometric isomorphism of these spaces. To see this, define for $v\in\H_\bxi$ the function
\begin{equation}
	(Tv)(g\bullet x_\circ) := \spro{v}{\bxi(g)u_\bxi}_{\H_\bxi},
\end{equation}
which is well-defined on $X$, continuous and bounded by $\|v\|$. Then $T\bxi(h)u_\bxi = L_h\Phi_\bxi$, as 
\begin{equation}
\spro{\bxi(h)u_\bxi}{\bxi(g)u_\bxi}_{\H_\bxi} = \spro{u_\bxi}{\bxi(h^{-1}g)u_\bxi}_{\H_\bxi}=\Phi_\bxi(h^{-1}g\bullet x_\circ),\end{equation} 
and thus
\begin{equation}
	\spro{\bxi(g_1)u_\bxi}{\bxi(g_2)u_\bxi}_{\H_\bxi} = \Phi_\bxi(g_1^{-1}g_2\bullet x_\circ) = \spro{L_{g_1}\Phi_\bxi}{L_{g_2}\Phi_\bxi}_\bxi .
\end{equation}
Hence $T$ is isometric on the dense subspace $\spann\{\bxi(g)u_\bxi\}$ and extends to an isometry $\H_\bxi\to\tilde\H_\bxi$ with dense range, i.e., to a unitary map.  Moreover $T\bxi(h) = L_h T$, i.e.\ the diagram
\begin{center}
\begin{tikzcd}
	 \H_\bxi \arrow[r,"\bxi(h)"] \arrow[d,"T"'] & \H_\bxi\arrow[d,"T"]\\
	\tilde\H_\bxi \arrow[r,"L_h"]  & \tilde\H_\bxi 
\end{tikzcd}
\end{center}
commutes and translations act unitarily on $\tilde\H_\bxi$. We will use the notation $\H_\bxi$ for the reproducing kernel Hilbert space constructed this way (and in doing so realise the representation spaces of irreducible representations in terms of continuous functions on $X$). In this realisation $u_\bxi$ corresponds to $\Phi_\bxi$, and for arbitrary 
$v\in\H_\bxi$ the value $v(x)$ at $x=g\bullet x_\circ\in X$ is given by the inner product $v(g\bullet x_\circ) = \spro{v}{L_{g} \Phi_\bxi}_\bxi$; in particular 
\begin{equation}\label{eq:rkhs-bound}
	|v(x)|\le \|v\|_\bxi,\qquad x\in X.
\end{equation}

The dual space $\mathcal H_\bxi'$ is realised in terms of the contragredient representation $\overline{\bxi}$ as $\mathcal H_\bxi' \simeq \mathcal H_{\overline\bxi}$ with $\Phi_{\overline\bxi} = \overline{\Phi_\bxi}$. Note that for symmetric pairs $\overline{\Phi_\bxi}=\Phi_\bxi$ and this distinction disappears. The duality is given by the bilinear pairing
\begin{equation}
	\langle\overline{f_1},f_2\rangle_{\bar\bxi,\bxi} := \spro{f_2}{f_1}_\bxi,\qquad f_1,f_2\in\H_\bxi,
\end{equation}
and as $\spro{L_g\Phi_\bxi}{L_h\Phi_\bxi}_\bxi=\Phi_\bxi((g^{-1}h)\bullet x_\circ)$ this gives
\begin{equation}
     \left\langle   \int_G \psi(h\bullet x_\circ) L_h \overline{\Phi_\bxi} \d h ,  \int_G \varphi(g\bullet x_\circ) L_g \Phi_\bxi  \d g   \right\rangle_{\bar\bxi,\bxi} =
     \iint \psi(h\bullet x_\circ)\,   \Phi_\bxi((g^{-1} h)\bullet x_\circ )\, \varphi(g\bullet x_\circ) \d h \d g
\end{equation}
for any $\psi,\varphi\in\mathrm L^1(X)$.

\begin{rem}
If $G$ is compact with normalised Haar measure, Schur's orthogonality relations give 
\begin{equation} 
\int_G|\spro{v}{\bxi(g)u_\bxi}|^2\d g = d_\bxi^{-1}\|v\|^2
\end{equation}  
with $d_\bxi=\dim\H_\bxi$. Hence $\H_\bxi\subset\mathrm L^2(X)$ and $\|v\|_\bxi^2 = d_\bxi\|v\|_{\mathrm L^2(X)}^2$. In the non-compact case the elements of $\H_\bxi$ are in general not square integrable.
\end{rem}

The following identity is occasionally useful when doing calculations.

\begin{lem}[Funk--Hecke type identities]\label{lem:funk-hecke}
Let $\varphi\in \mathrm L^1_{\rm rad}(X)$ be  zonal and $\psi\in\H_\bxi$. Then
\begin{equation}
    \int_X \varphi(x) \psi(x) \d x =c_\psi  \int_X \varphi(x) \Phi_\bxi(x) \d x
\end{equation}
with a constant $c_\psi$ depending on $\psi$ only. Furthermore, for all $g\in G$ 
\begin{equation}
\int_X \varphi(g\bullet x) \Phi_\bxi(x)\d x =    \int_X \varphi(x) (L_g \Phi_\bxi)(x) \d x =  \Phi_\bxi(g^{-1} \bullet x_\circ)  \; \int_X \varphi(x) \Phi_\bxi(x) \d x.
\end{equation}
\end{lem}
\begin{proof}
All integrals converge by \eqref{eq:rkhs-bound}. The proof is based on uniqueness of zonal functions within $\H_\bxi$. As $\varphi$ is zonal, we have $\varphi(x)=\varphi(k\bullet x)$ for $k\in\St$ and we can thus average the integral over $\St$
\begin{equation}
\begin{split}
   \int_X \varphi(x) \psi(x) \d x  &=  \int_{\St}\int_X \varphi(k^{-1} \bullet x) \psi(x)\d x \d k \\&
   = \int_{\St} \int_X \varphi(x) \psi(k\bullet x)\d x \d k = c_\psi  \int_X \varphi(x) \Phi_\bxi(x) \d x
\end{split}
\end{equation}
making use of the uniqueness of zonal functions within $\H_\bxi$ in the form of 
\begin{equation}
   \int_{\St} \psi(k\bullet x)\d k = c_\psi \Phi_\bxi(x).
\end{equation}
Averaging with respect to the stabiliser is in the realisation above the orthogonal projector onto $\spann\{\Phi_\bxi\}$. Thus $c_\psi = \spro{\psi}{\Phi_\bxi}_\bxi$ and $|c_\psi|\le \|\psi\|_\bxi$. The second integral follows now directly from the reproducing formula
\begin{equation}
\spro{L_g\Phi_\bxi}{\Phi_\bxi}_\bxi = \Phi_\bxi(g^{-1}\bullet x_\circ)
\end{equation}
and the lemma is proven.
\end{proof}

Using this  we obtain an explicit form of the Fourier transform. For $v\in \H_\bxi$ and integrable $\varphi\in\mathrm L^1(X)$ we obtain
\begin{equation}
\begin{split}
 (   \widehat\varphi(\bxi) v )(x_\circ)
    &=\spro{ \int_G \varphi( g\bullet x_\circ) \bxi( g)^* v \d  g }{\Phi_\bxi}_\bxi
    =  \int_G \varphi( g\bullet x_\circ) \spro{v}{L_{ g} \Phi_\bxi}_\bxi \d  g \\
    &= \int_G \varphi( g \bullet x_\circ)  v(  g \bullet x_\circ) \d  g
    = \int_X \varphi(x) v(x) \d x
\end{split}
\end{equation}
such that, as $\widehat\varphi(\bxi)v\in\ran P_\bxi=\spann\{\Phi_\bxi\}$,
\begin{equation}
 (   \widehat\varphi(\bxi) v )(x) = \Phi_\bxi(x) \int_X \varphi(y) v(y) \d y.
\end{equation}
To make this slightly more useful, we use the special elements $v=L_g\Phi_\bxi \in \H_\bxi$ for $g\in G$. Then 
\begin{equation}
      (   \widehat\varphi(\bxi) L_g\Phi_\bxi  )(x) = \Phi_\bxi(x) \int_X \varphi(y) \Phi_\bxi(g^{-1}\bullet y) \d y.
\end{equation}
But this implies from
\begin{equation}
\begin{split}
\trace(\bxi(g)\widehat\varphi(\bxi)) &= \spro{\bxi(g)\widehat\varphi(\bxi)\bxi(g)u_\bxi}{\bxi(g)u_\bxi}_\bxi
= \spro{\widehat\varphi(\bxi)\bxi(g)u_\bxi}{u_\bxi}_\bxi\\&
= \spro{\widehat\varphi(\bxi)L_g\Phi_\bxi}{\Phi_\bxi}_\bxi
=  \int_X \varphi(y) \Phi_\bxi(g^{-1} \bullet y) \d y
\end{split}
\end{equation}
the explicit form of the Fourier transform
\begin{equation}\label{eq:explicitFT}
     \langle w_\bxi^\varphi , \bxi(\cdot) u_\bxi\rangle  :  \quad  g\bullet x_\circ \mapsto  \int_X \varphi(y) \Phi_\bxi(g^{-1}\bullet y) \d y = (\varphi\star\overline{\Phi_\bxi})(g\bullet x_\circ),
\end{equation}
where we used \eqref{eq:Phi-inverse} to write it as a convolution, and the inversion formula
\begin{equation}
    \varphi(g\bullet x_\circ) = \int_{\widehat G_X} \bigg( \int_X \varphi(y) \Phi_\bxi(g^{-1}\bullet y) \d y \bigg) \d\mu(\bxi),
    \qquad\text{i.e.}\qquad \varphi = \int_{\widehat G_X} \varphi\star\overline{\Phi_\bxi}\d\mu(\bxi),
\end{equation}
to be understood in the weak sense. This also represents $w_\bxi^\varphi$ as function on $X$.
\begin{lem}
Let $\varphi \in \mathrm L^1(X)\cap \mathrm L^2(X)$. Then the Fourier transform $\widehat G_X \ni \bxi \mapsto \widehat \varphi(\bxi) \in \mathcal L(\mathcal H_\bxi)$ is given as
\begin{equation}
( \widehat \varphi(\bxi) v )(x) =  \Phi_\bxi(x) \int_X \varphi(y) v(y) \d y   
\end{equation}
for $v\in\mathcal H_\bxi \subset \mathrm C(X)$ and satisfies 
\begin{equation}  \trace(\bxi(g) \widehat \varphi(\bxi) ) = (\varphi\star\overline{\Phi_\bxi}) (g\bullet x_\circ), \end{equation}
such that the Plancherel identity 
\begin{equation}
    \int_X |\varphi(x)|^2 \d x = \int_{\widehat G_X} \| \varphi\star \overline{\Phi_\bxi} \|_{\mathcal H_\bxi'}^2 \d\mu(\bxi)
\end{equation}
holds true.
\end{lem}

For zonal functions the Fourier transform reduces to a scalar transform, the \emph{spherical transform}.

\begin{lem}[Spherical transform]\label{lem:spherical}
Let $f\in\mathrm L^1_{\rm rad}(X)$. Then 
\begin{equation}
    \widehat f(\bxi) = (\mathcal S f)(\bxi)\, P_\bxi,\qquad (\mathcal Sf)(\bxi) := \int_X f(x)\Phi_\bxi(x)\d x .
\end{equation}
In particular $\|w_\bxi^f\| = |\mathcal Sf(\bxi)|$, and for $f\in\mathrm L^1_{\rm rad}(X)\cap\mathrm L^2(X)$
\begin{equation}
	\|f\|_2^2 = \int_{\widehat G_X} |\mathcal Sf(\bxi)|^2\d\mu(\bxi).
\end{equation}
If moreover $\mathcal Sf\in\mathrm L^1(\widehat G_X,\mu)$ and $f$ is continuous at $x_\circ$, then 
\begin{equation}
f(x_\circ) = \int_{\widehat G_X}\mathcal Sf(\bxi)\d\mu(\bxi).
\end{equation}
\end{lem}
\begin{proof}
The lifting of $f$ is right invariant implying $\widehat f(\bxi) = P_\bxi\widehat f(\bxi)$ and also left invariant implying similarly  $\widehat f(\bxi)=\widehat f(\bxi)P_\bxi$. As $\rank P_\bxi=1$ this gives $\widehat f(\bxi) = c P_\bxi$ with the constant determined by 
\begin{equation}
c = \spro{\widehat f(\bxi)u_\bxi}{u_\bxi} = \int_G f(g\bullet x_\circ)\spro{\bxi(g)^*u_\bxi}{u_\bxi}\d g = \mathcal Sf(\bxi).
\end{equation}
The remaining statements follow from Plancherel's theorem and the inversion formula given in Section 2.2.
\end{proof}

\subsection{Convolution like products}\label{sec:products}
There are two more useful convolution like products on a homogeneous space, see also \cite{EbertWirth}. We again characterise them in terms of their Fourier transforms. Instead of just multiplying the Fourier transforms we can also take adjoints. This allows for two interesting versions. First the \emph{radial convolution} $\circledast$ characterised via
\begin{equation}
	\widehat{\varphi \circledast \psi}(\bxi) = \widehat\psi(\bxi) \widehat\varphi(\bxi)^* : \ran P_\bxi \to \ran P_\bxi
\end{equation}
which takes two functions on the homogeneous space and defines a zonal function. Explicitly, $\varphi\circledast\psi = \varphi^\star\star\psi$ (in terms of canonical liftings), i.e.,
\begin{equation}
	(\varphi\circledast\psi)(g\bullet x_\circ) = \int_G \overline{\varphi(h\bullet x_\circ)}\, \psi\big(h\bullet(g\bullet x_\circ)\big)\d h .
\end{equation}
The second one is characterised via
\begin{equation}
	\widehat{\varphi \circledcirc \psi}(\bxi) = \widehat\psi(\bxi)^* \widehat\varphi(\bxi) : \H_\bxi \to \H_\bxi
\end{equation}
and defines a function on the group $G$. Clearly not all functions on $G$ are obtained in this way as $\rank \widehat{\varphi \circledcirc \psi}(\bxi) \le \rank P_\bxi$. Explicitly, $\varphi\circledcirc\psi=\varphi\star\psi^\star$, i.e.,
\begin{equation}
	(\varphi\circledcirc\psi)(g) = \int_X \varphi(y)\overline{\psi(g^{-1}\bullet y)}\d y = \spro{\varphi}{L_g\psi}_{\mathrm L^2(X)}.
\end{equation}
The phase space transform introduced below is of this form.

\subsection{Phase space}\label{sec:phasespace}
For a unimodular type-I group the non-commutative phase space is understood as product $G\times \widehat G$. This has been used a lot for compact groups, see \cite{RuzhanskyTurunen}, or for nilpotent groups, see e.g. \cite{RuzhanskyFischer}.

Similarly, we want to understand $X\times\widehat G_X$ as non-commutative phase space for the homogeneous space $X$. For this we look at
\begin{itemize}
\item {\bfseries translations} $L_g$ arising from the group $G$;
\item {\bfseries modulations} $M_\bxi$ related to irreducible representations $\bxi\in\widehat G_X$ and given for us as multiplication by the spherical function $\Phi_\bxi$. 
\end{itemize}
This differs from the construction in \cite{IonescuTira} for the complex unit ball, where modulations are given by the (non-radial) plane waves of the Helgason--Fourier transform and the resulting transform resolves directions, see Section~\ref{sec:vector}. Spherical functions are available for any Gelfand pair and lead to a scalar phase space transform.

As $G$ is not commutative, we cannot expect modulations $M_\bxi$ to have any form of simple group structure. The product of two spherical functions will be zonal, but splits again into an integral over spherical functions, for details see also Section~\ref{sec:further}. Treating multiplications by $\Phi_\bxi$ as modulations allows us to define a scalar phase space transform from functions $\varphi : X\to\C$ to functions $\mathscr W \varphi : X \times \widehat G_X \to \C$ on the phase space. 

\begin{defn}
An \emph{admissible window} is a zonal function $\psi\in\mathrm L^1(X)\cap \mathrm L^\infty(X)$ which is continuous at $x_\circ$ with $\psi(x_\circ)\ne0$.
\end{defn}

Admissible windows are in particular square integrable. Typical examples are non-negative zonal $\psi\in\mathrm C_c(X)$, Gaussians on $\R^d$, heat kernels, and on compact $X$  the constant function $\psi=1$. For an admissible window $\psi$ and $\varphi\in\mathrm L^2(X)$ we use the bilinear pairing $\langle \varphi,f\rangle=\int_X\varphi f\d x$ to define
\begin{equation}
    \mathscr W_\psi \varphi (g,\bxi) = \langle\varphi,L_g M_\bxi \psi\rangle = \int_X \Phi_\bxi(x) \varphi(g\bullet x) \psi(x) \d x = \int_X\varphi(x)  \Phi_\bxi(g^{-1} \bullet x)  \psi(g^{-1} \bullet x) \d x .
\end{equation}
As the window function and $\Phi_\bxi$ are zonal, i.e. as $\psi(k \bullet x) =  \psi(x)$ for all $x\in X$ and $k\in\St$, we have $\mathscr W_\psi\varphi(gk,\bxi)=\mathscr W_\psi\varphi(g,\bxi)$ and this phase space transform can be treated as a function on the non-commutative phase space $X\times \widehat G_X$. We write
\begin{equation}
   \mathscr W_{\psi} \varphi(x,\bxi) =  \int_X  \varphi(y) \Phi_\bxi(g^{-1}\bullet y)   \psi(g^{-1}\bullet y) \d y = \int_X \varphi(y)\, (T_x(\Phi_\bxi\psi))(y)\d y,\qquad x=g\bullet x_\circ,
\end{equation}
where $T_xf(y) = f(g^{-1}\bullet y)$ with $x=g\bullet x_\circ$ denotes the translation of a zonal function $f$ to the point $x$. 

Some elementary properties are apparent. As $|\Phi_\bxi(y)|\le 1$ the invariance of the measure implies in combination with Cauchy--Schwarz inequality
\begin{equation}
   | \mathscr W_{\psi} \varphi(x,\bxi) | \le \|\varphi\|_2 \|\psi\|_2 .
\end{equation}
The function $\mathscr W_{\psi}\varphi : X\times \widehat G_X\to \C$ is continuous in the first argument, as $x\mapsto T_x(\Phi_\bxi\psi)\in\mathrm L^2(X)$ is continuous by strong continuity of the regular representation. We endow $\widehat G_X$ with the topology of locally uniform convergence of the spherical functions $\Phi_\bxi$, i.e. with the Gelfand topology of the spectrum of $\mathrm L^1_{\rm rad}(X)$. Then dominated convergence shows that $\bxi\mapsto\Phi_\bxi\psi\in\mathrm L^2(X)$ is continuous, and $\mathscr W_\psi\varphi$ is jointly continuous. Hence $\mathscr W_{\psi} : \mathrm L^2(X) \to \mathrm C_{\rm b}(X\times \widehat G_X)$ is continuous.

The key structural property of $\mathscr W_\psi$ is that each slice $\mathscr W_\psi\varphi(\cdot,\bxi)$ is obtained from $\varphi$ by a spherical Fourier multiplier.

\begin{prop}\label{prop:multiplier}
Let $\psi$ be an admissible window and $\varphi\in\mathrm L^2(X)$. Then $\mathscr W_\psi\varphi(\cdot,\bxi)\in\mathrm L^2(X)$ for each $\bxi\in\widehat G_X$ and 
\begin{equation}
    \widehat{\mathscr W_\psi\varphi(\cdot,\bxi)}(\boeta) = m_\psi(\bxi,\boeta)\,\widehat\varphi(\boeta),\qquad
    m_\psi(\bxi,\boeta) = \int_X \Phi_\bxi(x)\psi(x)\overline{\Phi_\boeta(x)}\d x,
\end{equation}
for $\mu$-almost all $\boeta\in\widehat G_X$.
\end{prop}
\begin{proof}
Let $\kappa=\Phi_\bxi\psi\in\mathrm L^1_{\rm rad}(X)$ and $\kappa^\vee(g\bullet x_\circ) := \kappa(g^{-1}\bullet x_\circ)$ denote the reflection of $\kappa$ at the base point. Then $\kappa^\vee$ is again zonal and integrable with $\|\kappa^\vee\|_1=\|\kappa\|_1$, and 
\begin{equation}
	\mathscr W_\psi\varphi(g\bullet x_\circ,\bxi) = \int_G \varphi(h\bullet x_\circ)\kappa(g^{-1}h\bullet x_\circ)\d h = (\varphi\star\kappa^\vee)(g\bullet x_\circ).
\end{equation}
Thus $\mathscr W_\psi\varphi(\cdot,\bxi)\in\mathrm L^2(X)$ and $\widehat{\varphi\star\kappa^\vee}(\boeta)=\widehat{\kappa^\vee}(\boeta)\widehat\varphi(\boeta)$. By Lemma~\ref{lem:spherical} and $\widehat\varphi(\boeta)=P_\boeta\widehat\varphi(\boeta)$ the claim follows with 
\begin{equation}
m_\psi(\bxi,\boeta)=\mathcal S\kappa^\vee(\boeta) = \int_G\kappa(g^{-1}\bullet x_\circ)\Phi_\boeta(g\bullet x_\circ)\d g = \int_X\kappa\,\overline{\Phi_\boeta}\d x,
\end{equation}
using \eqref{eq:Phi-inverse}.
\end{proof}

\subsection{Marginals}\label{sec:marginals}
Note that 
\begin{equation} 
P_\bxi = \widehat{\delta_{\St}}(\bxi),
\end{equation} 
where $\delta_{\St}$ denotes the normalised Haar measure of $\St$ considered as a measure on $G$ and thus the lifting of $\delta_{x_\circ}$. Here the Fourier transform is extended naturally to finite Radon measures. By Fourier inversion we obtain the weak / oscillatory integral
\begin{equation}
    \int_{\widehat G_X} \Phi_\bxi(x) \d \mu(\bxi) = \delta_{x_\circ}.
\end{equation}
This leads to the \emph{linear} marginals of the phase space transform $\mathscr W_\psi$.

\begin{prop}\label{prop:linear-marginals}
Let $\psi$ be an admissible window.
\begin{enumerate}
\item Let $\varphi\in\mathrm L^2(X)$ be continuous at $x=g\bullet x_\circ$ and assume that $\bxi\mapsto\mathscr W_\psi\varphi(x,\bxi)$ is $\mu$-integrable. Then 
\begin{equation}
   \int_{\widehat G_X} \mathscr W_{\psi}  \varphi(x,\bxi) \d\mu(\bxi) = \varphi(x) \psi(x_\circ).
\end{equation}
\item Let $\varphi\in\mathrm L^1(X)\cap\mathrm L^2(X)$. Then
\begin{equation}
    \int_X \mathscr W_{\psi}  \varphi(x,\bxi) \d x = \mathcal S\psi(\bxi) \int_X \varphi(y) \d y ,\qquad \mathcal S\psi(\bxi) = \int_X\psi\,\Phi_\bxi\d x = \langle w_\bxi^\psi,u_\bxi\rangle.
\end{equation}
\end{enumerate}
\end{prop}
\begin{proof}
(1) Let $F_g(z) = \varphi(g\bullet z)\psi(z)$. As $\Phi_\bxi$ is zonal, 
\begin{equation}
\mathscr W_\psi\varphi(x,\bxi) = \int_X F_g\Phi_\bxi\d z = \mathcal S F_g^\natural(\bxi)
\end{equation}
with the radial average $F_g^\natural(z) = \psi(z)\int_{\St}\varphi(gk\bullet z)\d k$. As $\St$ is compact and $\varphi$ is continuous at $g\bullet x_\circ$, $F_g^\natural$ is continuous at $x_\circ$ with value $\varphi(x)\psi(x_\circ)$, and Lemma~\ref{lem:spherical} applies.
(2) By Fubini and \eqref{eq:inv-integral},
\begin{equation}
	\int_X\mathscr W_\psi\varphi(x,\bxi)\d x = \int_X\varphi(y)\int_G (\Phi_\bxi\psi)(g^{-1}\bullet y)\d g\d y = \int_X\varphi(y)\d y\int_X\Phi_\bxi\psi\d x .
\end{equation}
Finally 
\begin{equation}
\langle w_\bxi^\psi,u_\bxi\rangle = \spro{\widehat\psi(\bxi)u_\bxi}{u_\bxi}=\mathcal S\psi(\bxi)
\end{equation}
follows by Lemma~\ref{lem:spherical}.
\end{proof}

The integrability assumption in (1) holds for instance for $\varphi,\psi\in\mathrm C^\infty_c(X)$ if $G$ is a compact Lie group or $X$ a Riemannian symmetric space of the non-compact type. It cannot be dropped in general.
The linear spatial marginal (2) only sees the mean $\int\varphi$ and appears to be much less useful. The natural objects are the \emph{quadratic} marginals, which are the analogues of the Euclidean identities $\int|V_\psi f(x,\xi)|^2\d x = (|\widehat f|^2*|\widehat\psi|^2)(\xi)$ and $\int|V_\psi f(x,\xi)|^2\d\xi=(|f|^2*|\psi|^2)(x)$ for windowed Fourier transforms.

\begin{thm}[Quadratic marginals and weighted Moyal identity]\label{thm:weighted}
Let $\psi$ be an admissible window, $\varphi\in\mathrm L^2(X)$ and 
\begin{equation}
   \rho_\psi(\boeta) = \int_X |\psi(x)|^2|\Phi_\boeta(x)|^2\d x,\qquad \boeta\in\widehat G_X.
\end{equation}
\begin{enumerate}
\item For every $\bxi\in\widehat G_X$
\begin{equation}
	\int_X|\mathscr W_\psi\varphi(x,\bxi)|^2\d x = \int_{\widehat G_X} |m_\psi(\bxi,\boeta)|^2\,\|w_\boeta^\varphi\|^2\d\mu(\boeta).
\end{equation}
\item For every $x=g\bullet x_\circ\in X$
\begin{equation}
\begin{split}
	\int_{\widehat G_X}|\mathscr W_\psi\varphi(x,\bxi)|^2\d\mu(\bxi) &= \int_X|\psi(z)|^2\,\bigg|\int_{\St}\varphi(gk\bullet z)\d k\bigg|^2\d z
	\\& \le \int_X |\psi(z)|^2\int_{\St}|\varphi(gk\bullet z)|^2\d k\d z.
\end{split}
\end{equation}
\item Using the left invariant operator $ \rho_\psi(D)$ with symbol $\rho_\psi(\boeta)\,\mathrm I$ the identity 
$\mathscr W_\psi^*\mathscr W_\psi = \rho_\psi(D)$ holds true, i.e., we have 
\begin{equation} 
 \|\mathscr W_\psi\varphi\|^2_{\mathrm L^2(X\times\widehat G_X,\d x\otimes\mu)} = \int_{\widehat G_X}\rho_\psi(\boeta)\,\|w_\boeta^\varphi\|^2\d\mu(\boeta).
 \end{equation} 
 Furthermore $0<\rho_\psi(\boeta)\le\|\psi\|_2^2$ for all $\boeta$. In particular $\mathscr W_\psi$ is injective on $\mathrm L^2(X)$ with norm bound $\|\mathscr W_\psi\|\le\|\psi\|_2$. 
\end{enumerate}
\end{thm}
\begin{proof}
(1) follows from Proposition~\ref{prop:multiplier} and Plancherel's theorem on $X$. For (2) we use the notation of the proof of Proposition~\ref{prop:linear-marginals}: $F_g^\natural\in\mathrm L^1_{\rm rad}\cap\mathrm L^2(X)$ as $\varphi,\psi\in\mathrm L^2$ and $\psi\in\mathrm L^\infty$, and $\mathscr W_\psi\varphi(x,\cdot)=\mathcal SF_g^\natural$. The identity is the Plancherel formula of Lemma~\ref{lem:spherical}, the inequality is Jensen's. For (3) integrate (1) over $\bxi$ and use Tonelli. As $m_\psi(\cdot,\boeta)=\mathcal S(\psi\overline{\Phi_\boeta})$ with $\psi\overline{\Phi_\boeta}\in\mathrm L^1_{\rm rad}\cap\mathrm L^2(X)$, Lemma~\ref{lem:spherical} gives $\int|m_\psi(\bxi,\boeta)|^2\d\mu(\bxi)=\rho_\psi(\boeta)$. Polarisation gives the operator identity. Finally $|\Phi_\boeta|\le1$ gives the upper bound, while $\Phi_\boeta(x_\circ)=1$ and the continuity of $\Phi_\boeta$ and $\psi$ at $x_\circ$ give $|\psi\Phi_\boeta|>0$ on a neighbourhood of $x_\circ$, which has positive measure. Injectivity follows from (3) and Plancherel.
\end{proof}


\begin{rem}
By the first statement of this theorem the energy $\int_X|\mathscr W_\psi\varphi(x,\bxi)|^2\d x$ depends on $\varphi$ only through $\boeta\mapsto\|w^\varphi_\boeta\|$; the transform resolves only ``absolute frequencies''. This explains the lack of directional resolution observed in the Euclidean example in Section~\ref{sec:euclid}.
\end{rem}

\begin{rem}
\begin{enumerate}
\item For $X=G=\R^d$, $\St=\{0\}$, the spherical functions are characters, $|\Phi_\boeta|=1$, so $\rho_\psi\equiv\|\psi\|_2^2$ and Theorem~\ref{thm:weighted} reduces to the classical Moyal identity for the short-time Fourier transform. In particular, in this case $\|\psi\|_2^{-1}\mathscr W_\psi$ is an isometry.
\item In all later examples detailed out in Sections~\ref{sec:spheres}--\ref{sec:disk} one has $\operatorname{ess\,inf}\rho_\psi=0$ and $\mathscr W_\psi$ fails to be boundedly invertible. In fact, 
\begin{itemize}
\item on spheres $\mathbb S^{d-1}$, $d\ge 3$ one has $\rho_\psi(k)\sim c_\psi/\dim\mathscr H_k$ (Equation \eqref{eq:rho_sphere_asymp}); 
\item on $\R^d$ as homogeneous space of the Euclidean motion group one has $\rho_\psi(\lambda)\sim c_\psi\lambda^{1-d}$
(Equation~\eqref{eq:rho-euclid}); 
\item on $\C_+$ as homogeneous space of the group of Möbius transforms one has $\rho_\psi(\lambda)\sim c_\psi\lambda^{-1}$ (Proposition~\ref{prop:weight-decay}). 
\end{itemize} 
Hence $\mathscr W_\psi$ is not bounded below; the reconstruction $\varphi=\rho_\psi(D)^{-1}\mathscr W_\psi^*\mathscr W_\psi\varphi$ involves an unbounded Fourier multiplier.
\item The symbol $m_\psi(\bxi,\boeta)$ is the analogue of $\widehat\psi(\eta-\xi)$; for symmetric Gelfand pairs it is symmetric in $\bxi$ and $\boeta$.
\end{enumerate}
\end{rem}

Part (2) of Theorem~\ref{thm:weighted} shows in particular that spherical Plancherel applied to a localised function $\varphi\cdot T_x\psi$ only recovers its radial average around $x$. Isometric windowed transforms therefore require either modified modulations, as in \cite{GhobberOmri,BaccarHamadiHerch,HassiniTrimeche}, or vector-valued coefficients. We opt for the latter and provide details in Section~\ref{sec:vector}.

\subsection{A vector-valued phase space transform}\label{sec:vector}
The loss of isometry in Theorem~\ref{thm:weighted} is due to the scalar nature of $\mathscr W_\psi$. Localising $\varphi$ first and then taking the full Fourier transform gives an isometric transform. For an admissible window $\psi$, $\varphi\in\mathrm L^2(X)$ and $x=g\bullet x_\circ$ the function $\varphi\cdot T_x\psi$ belongs to $\mathrm L^1(X)\cap\mathrm L^2(X)$, and we define
\begin{equation}
	\mathscr V_\psi\varphi(x,\bxi) := w_\bxi^{\varphi\cdot T_x\psi}\in\H_\bxi',\qquad\text{i.e.}\qquad \widehat{\varphi\cdot T_x\psi}(\bxi) = u_\bxi\otimes\mathscr V_\psi\varphi(x,\bxi).
\end{equation}

\begin{prop}\label{prop:vector}
Let $\psi$ be an admissible window and $\varphi\in\mathrm L^2(X)$.
\begin{enumerate}
\item The Moyal identity
\begin{equation}
\int_X\int_{\widehat G_X}\|\mathscr V_\psi\varphi(x,\bxi)\|^2_{\H_\bxi'}\d\mu(\bxi)\d x = \|\psi\|_2^2\,\|\varphi\|_2^2
\end{equation}
holds true.
\item For $x=g\bullet x_\circ$ we have $\mathscr W_\psi\varphi(x,\bxi) = \langle\mathscr V_\psi\varphi(x,\bxi),\bxi(g)u_\bxi\rangle$ and thus 
\begin{equation} |\mathscr W_\psi\varphi(x,\bxi)|\le\|\mathscr V_\psi\varphi(x,\bxi)\|. \end{equation}
\end{enumerate}
\end{prop}
\begin{proof}
(1) Plancherel's theorem gives $\int\|\mathscr V_\psi\varphi(x,\bxi)\|^2\d\mu(\bxi) = \|\varphi\, T_x\psi\|_2^2$, and by \eqref{eq:inv-integral}
\begin{equation}
\int_X\|\varphi\, T_x\psi\|_2^2\d x = \int_X|\varphi(y)|^2\int_G|\psi(g^{-1}\bullet y)|^2\d g\d y = \|\psi\|_2^2\|\varphi\|_2^2.
\end{equation}
(2) is the explicit formula \eqref{eq:explicitFT} applied to $\varphi\cdot T_x\psi$.
\end{proof}

In the realisation of Section~\ref{sec:rkhs}, we identify $\mathscr V_\psi\varphi(x,\bxi)$ via the Riesz isomorphism with a vector $v\in\H_\bxi$, i.e., with a continuous function on $X$. Then (2) says that $\mathscr W_\psi\varphi(x,\bxi)=\overline{v(x)}$ and hence the scalar transform is the evaluation of the vector-valued one at the point $x$ itself. This explains the inequality $\|\mathscr W_\psi\varphi\|\le\|\psi\|_2\|\varphi\|_2$ and the failure of the Moyal identity for $\mathscr W_\psi$. Without the rank-one assumption, e.g.\ for $\St=\{1\}$ and non-abelian $G$, the same construction with the full operator-valued Fourier transform $\widehat{\varphi\cdot L_g\psi}(\bxi)$ gives the continuous Gabor transform of \cite{GhaaniFarashahiKamyabiGol} on $G\times\widehat G$ (see also \cite{RuzhanskyTurunen} for the compact case). On Riemannian symmetric spaces of rank one a transform of this type, with translations replaced by radially averaged translations, is considered in \cite{ElKassimiBoujeddaineFahlaoui}.

\begin{rem}\label{rem:ionescu-tira}
For the complex unit ball $B=\{z\in\C^n\mid |z|<1\}$, $G=\mathrm{SU}(n,1)$ and $\St=\mathrm U(n)$, the transform $\mathscr V_\psi$ is the voice transform of Ionescu-Tira \cite{IonescuTira},
\begin{equation}
	V_\psi f(z,b) = \int_B f(w)\, P_{-\lambda,\zeta}(w)\,\overline{\psi(\sigma_z(w))}\d\mu(w),\qquad b=(\lambda,\zeta)\in\R\times\partial B,
\end{equation}
with translations given by involutive automorphisms $\sigma_z$ of $B$ (denoted $\varphi_z$ in \cite{IonescuTira}, satisfying $\sigma_z(0)=z$) and modulations by the plane waves 
\begin{equation} 
  P_{\lambda,\zeta}(w) = \big((1-|w|^2)/|1-\langle w,\zeta\rangle|^2\big)^{(n+\i\lambda)/2}. 
\end{equation} 
The representation spaces are realised as $\mathrm L^2(\partial B)$ by means of these plane waves; for $n=1$ this is the Poisson transform model of Section~\ref{sec:disk}. Up to this realisation, the normalisation of the measures, the change $\lambda\leftrightarrow-\lambda$ and replacing $\psi$ by $\overline\psi$, Proposition~\ref{prop:vector}(1) is \cite[Theorem~3.1]{IonescuTira}. In \cite{IonescuTira} the transform is extended to distributions, weighted coorbit spaces are introduced and Banach frames are constructed. The scalar transform $\mathscr W_\psi$, Theorem~\ref{thm:weighted} and the relation between both transforms in Proposition~\ref{prop:vector}(2) are not considered there.
\end{rem}

\subsection{$\mathscr W$-Localisation operators} The scalar phase space transform $\mathscr W_\psi$ can be used to define localisation operators. 
For a bounded measurable function $F : X\times\widehat G_X \to \C$ we define the localisation operator $\mathscr L_{F,\psi} \in\mathcal L(\mathrm L^2(X))$ in terms of its sesquilinear form
\begin{equation}
 \mathfrak l_F^\psi[\varphi,\chi] :=  \iint  F(x,\bxi) \mathscr W_\psi \varphi(x,\bxi)  \overline{\mathscr W_\psi \chi(x,\bxi) }\d x\d \mu(\bxi).
\end{equation}
Operators of this form will be studied in a forthcoming paper, but some elementary properties of such operators are apparent. The operator is bounded with $\|\mathscr L_{F,\psi}\|_{2\to2} \le \|\psi\|_2^2 \|F\|_\infty$ and for $F\rho_\psi \in \mathrm L^1(X\times \widehat G_X)$ the operator is trace class. We prove the latter. It is clearly sufficient to show that the operator $A: \mathrm L^2(X)\to \mathrm L^2(X\times\widehat G_X)$
\begin{equation}
    A \varphi(x,\bxi) = \sqrt{|F(x,\bxi)| } \mathscr W_\psi\varphi(x,\bxi)
\end{equation}
is Hilbert--Schmidt. Indeed, for any orthonormal basis $\chi_k$ of $\mathrm L^2(X)$ 
\begin{equation}
\begin{split}
   \sum_k \|A\chi_k\|^2 &= \iint |F(g\bullet x_\circ,\bxi)| \sum_{k} |\langle \chi_k,L_gM_\bxi \psi \rangle|^2 \d \mu(\bxi)\d g 
\\&= \iint |F(g\bullet x_\circ,\bxi)|  \| L_gM_\bxi \psi \|^2 \d \mu(\bxi)\d g 
=\iint |F(x,\bxi)| \rho_\psi(\bxi) \d \mu(\bxi)\d x
\end{split}
\end{equation}
Denoting by $U$ the operator of multiplication by $F/|F|$ (set to $0$ where $F=0$) on $\mathrm L^2(X\times\widehat G_X)$, we have $\mathfrak l_F^\psi[\varphi,\chi]=\spro{UA\varphi}{A\chi}$, i.e., $\mathscr L_{F,\psi}=A^*UA$, and thus $\|\mathscr L_{F,\psi} \|_{S_1} \le \|U\|\,\|A\|_{\rm HS}^2 \le \|F\rho_\psi\|_1$.

\subsection{Further formulas for spherical functions}\label{sec:further}
\subsubsection{Reproducing formula and translated Dirac measures} The reproducing formula for $\H_\bxi$ implies
\begin{equation}
\spro{\Phi_\bxi(g\bullet \cdot)}{\Phi_\bxi}_\bxi = \spro{L_{g^{-1}}\Phi_\bxi}{\Phi_\bxi}_\bxi = \Phi_\bxi(g\bullet x_\circ) 
\end{equation}
and thus an integral formula containing two translated spherical functions related to the same representation.
Decomposing the Dirac measure into a Fourier integral yields
\begin{equation}
\int_{\widehat G_X} \Phi_\bxi(x)\d\mu(\bxi) = \delta_{x_\circ}, \qquad \text{i.e.}\qquad
\int_{\widehat G_X}  \int_X \Phi_\bxi(x) \varphi(x) \d x \d\mu(\bxi) =  \varphi(x_\circ)
\end{equation}
for all $\varphi\in\mathrm C_c(X)$ with $\mathcal S\varphi^\natural\in\mathrm L^1(\mu)$, such that applying translations to both sides yields
\begin{equation}
\int_{\widehat G_X} \Phi_\bxi(g^{-1}\bullet x)\d\mu(\bxi) = \delta_{g\bullet x_\circ}.
\end{equation}

\subsubsection{Products of spherical functions}
For $\boeta_1,\boeta_2\in\widehat G_X$ the product 
\begin{equation}
	\Phi_{\boeta_1}(g\bullet x_\circ)\Phi_{\boeta_2}(g\bullet x_\circ) = \spro{u_{\boeta_1}\otimes u_{\boeta_2}}{(\boeta_1\otimes\boeta_2)(g)\, u_{\boeta_1}\otimes u_{\boeta_2}}
\end{equation}
is a continuous zonal function of positive type with value $1$ at $x_\circ$. By the Bochner--Godement theorem for Gelfand pairs, see \cite[Ch.~IV]{HelgasonGGA}, there is a unique probability measure $\nu_{\boeta_1,\boeta_2}$ on the set of spherical functions of positive type such that
\begin{equation}
   \Phi_{\boeta_1}(x) \Phi_{\boeta_2}(x) = \int \Phi_\bxi(x) \d\nu_{\boeta_1,\boeta_2}(\bxi).
\end{equation}
As $\boeta_1$ is weakly contained in the regular representation, Fell's absorption principle shows that so is $\boeta_1\otimes\boeta_2$, and $\nu_{\boeta_1,\boeta_2}$ is supported in $\widehat G_X$.  For example, on $\R^2$
\begin{equation}
	\Phi_{\lambda_1}(x)\Phi_{\lambda_2}(x) = \frac1\pi\int_0^\pi \Phi_{s(\theta)}(x)\d\theta,\qquad s(\theta)=\sqrt{\lambda_1^2+\lambda_2^2-2\lambda_1\lambda_2\cos\theta},
\end{equation}
so that $\nu$ is supported in $[|\lambda_1-\lambda_2|,\lambda_1+\lambda_2]$.

\section{Spheres and the rotation group}\label{sec:spheres}
First, we  consider spheres $\mathbb S^{d-1} \subset\R^d$, $d\ge3$, and the rotation group $\SO(d)$ acting on them. Fixing a point of the sphere (without loss of generality we take the $d$-th basis vector $\mathbf e_d$), its stabiliser is isomorphic to $\SO(d-1)$ and we can identify $\mathbb S^{d-1}$ with the quotient $\SO(d) / \SO(d-1)$. 

\subsection{Basics}
As the rotation group is compact, we normalise its Haar measure. The induced measure on $\mathbb S^{d-1}$ is then the normalised surface measure. Irreducible representations of $\SO(d)$ seen by this action, i.e., irreducible representations $\bxi$ for which $P_\bxi\ne0$, can be parameterised by natural numbers $k\in\N_0$ and act irreducibly on homogeneous harmonic polynomials of degree $k$ by rotating coordinates. Furthermore, in this case $\rank P_\bxi =1$ and 
\begin{equation}
    \mathrm L^2(\mathbb S^{d-1}) \simeq \bigoplus_{k\in\N_0} \mathscr H_k(\mathbb S^{d-1})
\end{equation} 
with $\mathscr H_k(\mathbb S^{d-1})$ the space of spherical harmonics of degree $k$ on $\mathbb S^{d-1}$, i.e., of homogeneous harmonic polynomials of that degree restricted to the sphere. Its dimension is
\begin{equation}
	\d_k = \dim\mathscr H_k(\mathbb S^{d-1}) = \binom{k+d-1}{k}-\binom{k+d-3}{k-2},
\end{equation}
and the Plancherel measure (for the normalised Haar measure) is $\mu(\{k\})=\d_k$. The Fourier transform maps functions on the sphere to their coefficients with respect to spherical harmonics.

For each $k\in\N_0$ there is a unique zonal function on $\mathbb S^{d-1}$ given in terms of the Gegenbauer polynomial
\begin{equation}
   \mathcal Y_k(x) =  \frac{ \mathcal C^{(\frac d2-1)}_{k} (x\cdot \mathbf e_d) }{ \binom{k+d-3}{k} }
   \qquad\text{with}\quad \mathcal Y_k(\mathbf e_d)=1,
\end{equation}
as $\mathcal C^{(\alpha)}_k(1)=\binom{k+2\alpha-1}{k}$, 
and spherical harmonics of degree $k$ can be characterised as
\begin{equation}
   \mathscr H_k(\mathbb S^{d-1}) = \spann\{ L_A \mathcal Y_k \mid A \in \SO(d) \}
\end{equation}
with $\d_k\mathcal Y_k$ as reproducing kernel
\begin{equation}
    \spro{\varphi}{L_A\mathcal Y_k}_{\mathrm L^2(\mathbb S^{d-1})} = \frac1{\d_k}\,\varphi(A\mathbf e_d),\qquad \varphi\in\mathscr H_k(\mathbb S^{d-1}).
\end{equation}
Equivalently, the inner product of the reproducing kernel Hilbert space of Section~\ref{sec:rkhs} is given by $\spro{\cdot}{\cdot}_k = \d_k\spro{\cdot}{\cdot}_{\mathrm L^2}$. The inversion formula reads
\begin{equation}
	\varphi(x) = \sum_{k=0}^\infty \d_k\int_{\mathbb S^{d-1}}\varphi(y)\mathcal Y_k(x\cdot y)\d y,
\end{equation}
where we write $\mathcal Y_k(t)$ also for the function of $t=x\cdot\mathbf e_d$.
An explicit construction of a basis of $\mathscr H_k(\mathbb S^{d-1})$ is done recursively. Restricting rotations to the stabiliser $\SO(d-1)$, which acts on $\mathbf e_d^\perp \cap \mathbb S^{d-1} \simeq \mathbb S^{d-2}$, gives the branching rule 
\begin{equation}
	\mathscr H_k(\mathbb S^{d-1})\big|_{\SO(d-1)} \simeq \bigoplus_{j=0}^k \mathscr H_j(\mathbb S^{d-2}),
\end{equation}
the summand $j=0$ being spanned by $\mathcal Y_k$. For our treatment the aforementioned characterisation of $\mathscr H_k(\mathbb S^{d-1})$ is sufficient.

\subsection{Spherical phase space transforms}
Phase space actions on the sphere are group translations and modulations, the latter given in terms of multiplications by $\mathcal Y_k(x)$. We thus obtain as windowed Fourier transform on $\mathbb S^{d-1}$ 
\begin{equation}
    \mathscr W_\psi \varphi(x,k) = \frac{1}{ \binom{k+d-3}{k} }\int_{\mathbb S^{d-1}} \varphi(y) \mathcal C^{(\frac d2-1)}_{k} (y\cdot x) \psi(y\cdot x) \d y
\end{equation}
given in terms of a suitable zonal window function $x\mapsto \psi(x\cdot \mathbf e_d)$. The integral is taken with respect to the normalised surface measure. Choosing $\psi=1$ gives for fixed $k$ a multiple of the orthogonal projection of $\varphi$ onto $\mathscr H_k(\mathbb S^{d-1})$,
\begin{equation}
	\mathscr W_1\varphi(\cdot,k) = \frac1{\d_k}\,\Pi_{\mathscr H_k}\varphi,\qquad \rho_1(k) = \|\mathcal Y_k\|_2^2 = \frac1{\d_k}.
\end{equation}
In accordance with Proposition~\ref{prop:linear-marginals} we have $\sum_k \d_k\mathscr W_1\varphi(x,k)=\varphi(x)$, while Theorem~\ref{thm:weighted} gives $\mathscr W_1^*\mathscr W_1=\sum_k \d_k^{-1}\Pi_{\mathscr H_k}$; as $\d_k\to\infty$ this is not bounded below. Another reasonable choice of $\psi$ would be the heat kernel with parameter $\tau>0$, i.e.,
\begin{equation}
      \psi_\tau(x) = \sum_{k=0}^\infty \mathrm e^{-\tau \lambda_k}\, \d_k\, \mathcal Y_k(x) =  \sum_{k=0}^\infty \mathrm e^{-\tau \lambda_k}\, \d_k\, \frac{ \mathcal C^{(\frac d2-1)}_{k} (x\cdot \mathbf e_d) }{ \binom{k+d-3}{k} }, 
      \qquad  \lambda_k = k(k+d-2),
\end{equation}
$\lambda_k$ being the eigenvalues of $-\Delta_{\mathbb S^{d-1}}$. The heat kernel is positive, and smaller values of $\tau$ give better spatial localisation. 

\begin{lem}
Let $\psi$ be an admissible window and write $\psi(\theta)$ for its profile as a function of the geodesic distance $\theta=\arccos(x\cdot\mathbf e_d)\in[0,\pi]$. Then
\begin{equation}  \label{eq:rho_sphere}
   0 < \rho_\psi(k) \le \frac1{\d_k}\|\psi\|_\infty^2
\end{equation}
and
\begin{equation}  \label{eq:rho_sphere_asymp}
   \rho_\psi(k) = \frac1{\d_k}\bigg(\frac1\pi\int_0^\pi|\psi(\theta)|^2\d\theta+o(1)\bigg),\qquad k\to\infty .
\end{equation}
\end{lem}
\begin{proof}
The bound follows by direct calculation,
\begin{equation}
    \rho_\psi (k) = \int_{\mathbb S^{d-1}} |\psi(y)|^2 |\mathcal Y_k(y)|^2 \d y \le \|\psi\|_\infty^2  \int_{\mathbb S^{d-1}} |\mathcal Y_k(y)|^2 \d y
   =  \frac1{\d_k} \|\psi\|_\infty^2
\end{equation}
using that $\mathcal Y_k(1)=1$ such that $\|\mathcal Y_k\|^2 = \d_k^{-1}$, while positivity is part of Theorem~\ref{thm:weighted}.
For the asymptotics we use geodesic polar coordinates to write
\begin{equation}
\d_k\rho_\psi(k)=\int_0^\pi|\psi(\theta)|^2 g_k(\theta)\d\theta
\end{equation} 
with the explicit terms
\begin{equation}
	g_k(\theta)=c_d\,\d_k\,\mathcal Y_k(\cos\theta)^2\sin^{d-2}\theta,\qquad c_d=\frac{\Gamma(\frac d2)}{\sqrt\pi\,\Gamma(\frac{d-1}2)},
\end{equation}
where $c_d\sin^{d-2}\theta\d\theta$ arises from the normalised surface measure. As $\|\mathcal Y_k\|_2^2=\d_k^{-1}$, each $g_k$ is non-negative and normalised over $[0,\pi]$. Darboux's asymptotic formula for Gegenbauer polynomials, see \cite[Eq. (18.15.10)]{DLMF}, together with $\d_k\sim\frac{2k^{d-2}}{(d-2)!}$ gives, with $\alpha=\frac d2-1$,
\begin{equation}
	g_k(\theta)=\frac2\pi\cos^2\Big((k+\alpha)\theta-\frac{\alpha\pi}2\Big)+o(1)=\frac1\pi\Big(1+\cos\big((2k+2\alpha)\theta-\alpha\pi\big)\Big)+o(1)
\end{equation}
uniformly on $[\varepsilon,\pi-\varepsilon]$ for every $\varepsilon>0$. Thus, by the Riemann--Lebesgue lemma we obtain
\begin{equation}
\lim_{k\to\infty} \int_\varepsilon^{\pi-\varepsilon}|\psi(\theta)|^2g_k(\theta)\d\theta = \frac1\pi\int_\varepsilon^{\pi-\varepsilon}|\psi(\theta)|^2\d\theta.
\end{equation}
In particular $\lim_{k\to\infty} \int_\varepsilon^{\pi-\varepsilon}g_k(\theta) \d\theta = 1-\frac{2\varepsilon}\pi$ follows. As $g_k(\theta)$ is non-negative 
and integrates to $1$, the remaining part satisfies 
\begin{equation}
	\limsup_{k\to\infty}\int_{[0,\varepsilon)\cup(\pi-\varepsilon,\pi]}|\psi(\theta)|^2g_k(\theta)\d\theta\le\|\psi\|_\infty^2\,\frac{2\varepsilon}\pi .
\end{equation}
Letting $\varepsilon\to0$ gives \eqref{eq:rho_sphere_asymp}.
\end{proof}

Position-frequency representations on spheres were considered by Torrésani \cite{Torresani}. The vector-valued transform $\mathscr V_\psi$ of Section~\ref{sec:vector} corresponds, up to normalisation, to the spatially localised spherical harmonic transform of \cite{KhalidDurraniSadeghiKennedy}, i.e., to the spherical harmonic coefficients of $\varphi\cdot T_x\psi$, and $\|\mathscr V_\psi\varphi(x,k)\|^2$ is a local power spectrum.

\section{The Euclidean space and the rigid motions group}\label{sec:euclid}
Next we look at the example of the Euclidean space $\R^d$, $d\ge2$, but seen as homogeneous space of the special group of rigid motions $\operatorname{SE}(d) =   \R^d\rtimes \SO(d)$. This group is unimodular. To treat $\R^d$ as homogenous space, we set $x_\circ=0$
such that $\St=\SO(d)$ consists of rotations around the origin. Functions on $\R^d$ are zonal if and only if they are functions of $|x|$. We use Lebesgue measure on $\R^d$.

\subsection{Basics}
Irreducible representations of the Euclidean group seen from the homogeneous space are parameterised by a frequency parameter $\lambda\in\R_+$ (the trivial representation, $\lambda=0$, has Plancherel measure zero). For each such $\lambda>0$ there is a unique spherical function $\Phi_\lambda : \R^d \to \R$
given in terms of a Bessel function
\begin{equation}
   \Phi_\lambda(x) = \Gamma\bigg(\frac d2\bigg) \bigg(\frac{\lambda |x|}2\bigg)^{1-\frac d2}  \mathcal J_{\frac d2-1} (\lambda |x|) = \Gamma\bigg(\frac d2\bigg) \sum_{n=0}^\infty \frac{(-1)^n}{\Gamma(n+\frac d2) n!} \bigg(\frac{\lambda |x|}2\bigg)^{2n}
   = \int_{\mathbb S^{d-1}}\mathrm e^{\i\lambda x\cdot\omega}\d\omega,
\end{equation}
the integral again with respect to the normalised surface measure. The function $\Phi_\lambda(x)$ is thus of positive type and characterises the representation space  $\H_\lambda$ as its reproducing kernel Hilbert space, i.e., as completion of 
\begin{equation}
     \spann \{ \Phi_\lambda (\cdot-x) \mid x\in\R^d \} 
\end{equation}
with respect to the inner product
\begin{equation}
      \spro{ \Phi_\lambda (\cdot-x) }{ \Phi_\lambda (\cdot-y) }_\lambda  =  \Phi_\lambda(x-y).
\end{equation}
A related concrete model of the representation space is given by Herglotz wave functions. The map
\begin{equation} 
a\longmapsto \int_{\mathbb S^{d-1}}\mathrm e^{\i\lambda x\cdot\omega}a(\omega)\d\omega
\end{equation}
is unitary from $\mathrm L^2(\mathbb S^{d-1})$ onto $\H_\lambda$, mapping $\mathrm e^{-\i\lambda y\cdot\omega}$ to $\Phi_\lambda(\cdot-y)$.

\begin{figure}[ht]
\centering
\begin{tikzpicture}[scale=0.75]
\draw[->] (-5.2,0)--(5.2,0);
\draw[->] (0,-5.2)--(0,5.2);
\clip (-5.1,-5.1) rectangle (5.1,5.1);
\foreach \j in {2.405, 5.520, 8.654, 11.792, 14.931, 18.071, 21.212} {
	\draw[ultra thin, gray] (0,0) circle({\j/3});
}
\end{tikzpicture}
\caption{Nodal sets of $\Phi_\lambda$ on $\R^2$ for $\lambda=3$ (zeros of $\mathcal J_0$)}
\end{figure}
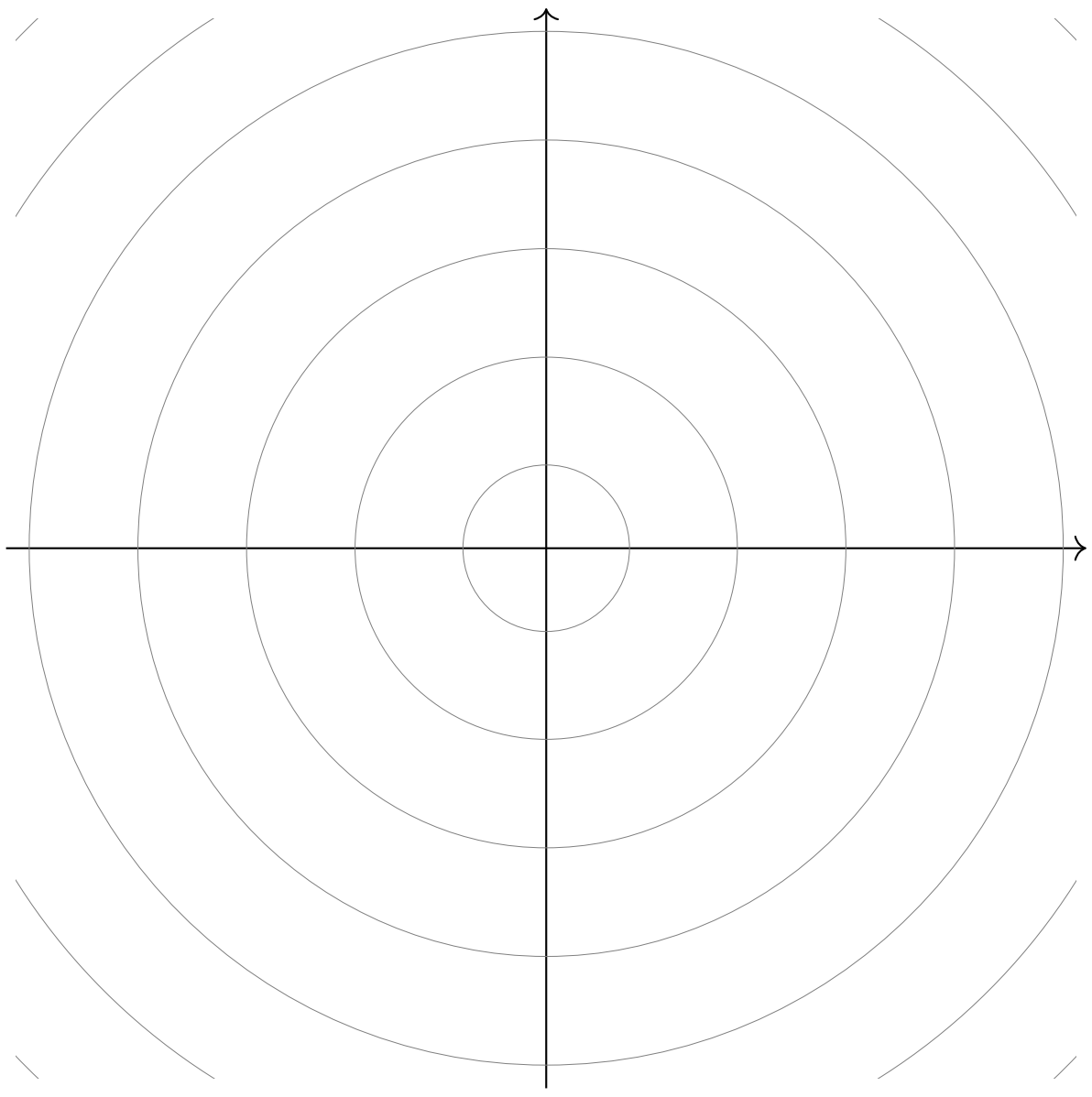

The $\operatorname{SE}(d)$-group-Fourier transform on $\R^d$ corresponds to the Fourier--Bessel transform of functions. Writing the Euclidean Fourier inversion formula in polar coordinates shows that the Plancherel measure on $\widehat G_X\simeq\R_+$ is
\begin{equation}
	\d\mu(\lambda) = m_d(\lambda)\d\lambda,\qquad m_d(\lambda) = \frac{2^{1-d}}{\pi^{d/2}\,\Gamma(\frac d2)}\,\lambda^{d-1}.
\end{equation}
For completeness we also give the asymptotic characterisation for $\Phi_\lambda$ 
\begin{equation}
    \Phi_\lambda(x) = \Phi_1(\lambda x) \sim \frac{ \Gamma\big(\frac d2\big) }{\sqrt\pi} \bigg(\frac{\lambda |x|}2\bigg)^{\frac{1-d}2}  \cos\bigg(\lambda|x| - \frac{(d-1)\pi}4 \bigg) ,\qquad \lambda \to \infty
\end{equation}
locally uniform with respect to $x\ne0$. For $d=3$ one has explicitly $\Phi_\lambda(x)=\sin(\lambda|x|)/(\lambda|x|)$.

\subsection{Phase space} We only give the formula for the transform and accompany it with some examples. The standard transforms on $\R^d$ (e.g., the windowed Fourier transform or the Fourier--Wigner transform) provide more detail and in particular a directional resolution of singularities, while the scalar ones presented here give only absolute frequencies. For radial $\varphi$ the transform is a windowed Hankel (Fourier--Bessel) transform with modulations given by multiplication with Bessel functions. In \cite{CzajaGigante,GhobberOmri,BaccarHamadiHerch} the modulation is modified to obtain a Plancherel formula, compare Theorem~\ref{thm:weighted}; the Euclidean example of \cite{DossehTodjroMensah} is of the same type. 

A useful window function should be the Gaussian. Thus a possible transform would be
\begin{equation}
    \mathscr W \varphi(x,\lambda) = \int_{\R^d} \varphi(y) \Phi_\lambda(x-y) \mathrm e^{-\frac{|x-y|^2}\tau } \d y
\end{equation}
with a scale parameter $\tau>0$. The relation to the classical short-time Fourier transform 
\begin{equation}
V_\psi\varphi(x,\eta)=\int_{\R^d}\varphi(y)\mathrm e^{-2\pi\i y\cdot\eta}\psi(y-x)\d y
\end{equation}
is made precise by the integral representation of $\Phi_\lambda$. As zonal windows on $\R^d$ are radial and in particular even, we obtain
\begin{equation}
	\mathscr W_\psi\varphi(x,\lambda) = \int_{\mathbb S^{d-1}} \mathrm e^{\i\lambda x\cdot\omega}\, V_\psi\varphi\Big(x,\frac{\lambda\omega}{2\pi}\Big)\d\omega,
\end{equation}
i.e., $\mathscr W_\psi$ is a phase-corrected spherical average of the short-time Fourier transform over the frequency sphere of radius $\lambda/2\pi$. The weight of Theorem~\ref{thm:weighted} satisfies
\begin{equation}\label{eq:rho-euclid}
	\rho_\psi(\lambda) = \int_{\R^d}|\psi(x)|^2\Phi_\lambda(x)^2\d x \sim \frac{\Gamma(\frac d2)^2}{2\pi}\Big(\frac\lambda2\Big)^{1-d}\int_{\R^d}|\psi(x)|^2|x|^{1-d}\d x,\qquad\lambda\to\infty ,
\end{equation}
for every admissible window $\psi$. Therefore $\rho_\psi(\lambda)\sim c_\psi \lambda^{1-d}$.

To see this, note first that the right-hand side is finite, as $|x|^{1-d}$ is locally integrable and bounded by $1$ for $|x|\ge1$, so that $\int_{\R^d}|\psi(x)|^2|x|^{1-d}\d x\le\frac{2\pi^{d/2}}{\Gamma(\frac d2)}\|\psi\|_\infty^2+\|\psi\|_2^2$. Next, $|\Phi_\lambda|\le1$ together with $|\mathcal J_\nu(r)|\lesssim r^{-1/2}$ for $r\ge1$ gives $\Phi_\lambda(x)^2\lesssim\min\{1,(\lambda|x|)^{1-d}\}$, i.e., the uniform bound
\begin{equation}\label{eq:majorant-euclid}
	\lambda^{d-1}\,\Phi_\lambda(x)^2\le C_d\,|x|^{1-d},\qquad\lambda>0,\ x\ne0 .
\end{equation}
By the asymptotics of $\Phi_\lambda$ above, and with $2\cos^2 a=1+\cos 2a$,
\begin{equation}
	(\lambda|x|)^{d-1}\Phi_\lambda(x)^2=\frac{2^{d-2}\Gamma(\frac d2)^2}{\pi}\Big(1+\cos\Big(2\lambda|x|-\frac{(d-1)\pi}2\Big)\Big)+r_\lambda(x),
\end{equation}
where $r_\lambda(x)\to0$ for every $x\ne0$ and $|r_\lambda(x)|\le C_d+\frac{2^{d-1}\Gamma(\frac d2)^2}{\pi}$ by \eqref{eq:majorant-euclid}. Multiplying by $|\psi(x)|^2|x|^{1-d}$ and integrating, the constant term gives the right-hand side of \eqref{eq:rho-euclid}. In polar coordinates the oscillating term equals a multiple of $\int_0^\infty|\psi(r)|^2\cos(2\lambda r-\frac{(d-1)\pi}2)\d r$, with $\psi(r)$ the profile of $\psi$, and tends to zero by the Riemann--Lebesgue lemma, as $|\psi(r)|^2\in\mathrm L^1(0,\infty)$ by the finiteness shown above. The remainder term tends to zero by dominated convergence with the integrable majorant $|\psi(x)|^2|x|^{1-d}$.

\subsection{Orthogonality relations}
The orthogonality relations of Bessel functions are based on the Hankel closure relation
\begin{equation}
	\int_0^\infty r\mathcal J_\nu(\lambda r)\mathcal J_\nu(\lambda'r)\d r = \lambda^{-1}\delta(\lambda-\lambda')
\end{equation}
and read
\begin{equation}
\begin{split}
	\frac1{2\pi^{\frac d2}  \Gamma\big(\frac d2\big)}   \int_{\R^d} \Phi_\lambda(x) \Phi_{\lambda'}(x) \d x &=  \bigg(\frac{\lambda\lambda'}4\bigg)^{1-\frac d2} \int_0^\infty r  \mathcal J_{\frac d2-1}(\lambda r) \mathcal J_{\frac d2-1}(\lambda'r)  \d r \\&=
     2^{d-2} \lambda^{1-d}
     \delta(\lambda-\lambda'),
\end{split}
\end{equation}
and thus
\begin{equation}
	\int_{\R^d}\Phi_\lambda(x)\Phi_{\lambda'}(x)\d x = m_d(\lambda)^{-1}\delta(\lambda-\lambda'),
\end{equation} 
in accordance with the Plancherel measure.

\section{The complex upper half plane and the Möbius group}\label{sec:halfplane}

We consider the complex upper half plane $\C_+ = \{ z\in \C \mid \Im z>0\}$ and Möbius transforms acting on it. For this we consider the special linear group 
\begin{equation}
	\SL_2(\R) := \{ A \in \R^{2\times 2} \mid \det A = 1 \}
\end{equation}
and the action
\begin{equation}
    	A\bullet z := \frac{a z+b}{c z+d} ,\qquad A = \begin{bmatrix} a&b\\c&d \end{bmatrix} \in \SL_2(\R)
\end{equation}
defined for $z\in\C_+$. Note that $\pm A$ define the same Möbius transform and the group of all these Möbius transforms is given by the projective special linear group 
\begin{equation} 
	\operatorname{PSL}_2(\R) = \SL_2(\R) / \{\pm I\}.
\end{equation}	
These Möbius transforms act transitively on $\C_+$. Furthermore, the stabiliser of the point $\i$ is given by 
\begin{equation}
         \operatorname{St}_\i = \{ A\in \SL_2(\R) \mid A\bullet \i = \i \} = \left\{ \begin{bmatrix} \cos\theta & \sin\theta \\ -\sin\theta & \cos\theta  \end{bmatrix} \mid \theta\in \R \!\!\mod 2\pi \right\} = \SO(2)\simeq \mathbb T
\end{equation} 
and is thus compact (its image in $\operatorname{PSL}_2(\R)$ corresponds to $\theta$ mod $\pi$). Therefore, $\C_+$ has a Möbius invariant measure. This is the hyperbolic measure given by the differential form
\begin{equation}
   	\frac{\d x \wedge\! \d y}{y^2}  \qquad\text{for}\quad z=x+\i y \in \C_+.
\end{equation}
The hyperbolic distance from $z\in\C_+$ to $\i$ is given by $\operatorname{arcosh}\frac{x^2+y^2+1}{2y}$, more generally 
\begin{equation}
	\cosh d(z,w) = 1+\frac{|z-w|^2}{2\Im z\,\Im w}.
\end{equation}
Geodesics in this distance are circles with centres on the real axis or vertical straight lines. To get a feeling for the invariant measure on $\C_+$ we observe that all zero angle triangles (i.e. with vertices on the real axis) have equal hyperbolic area. For each pair of them there is a Möbius transform mapping the first onto the second.

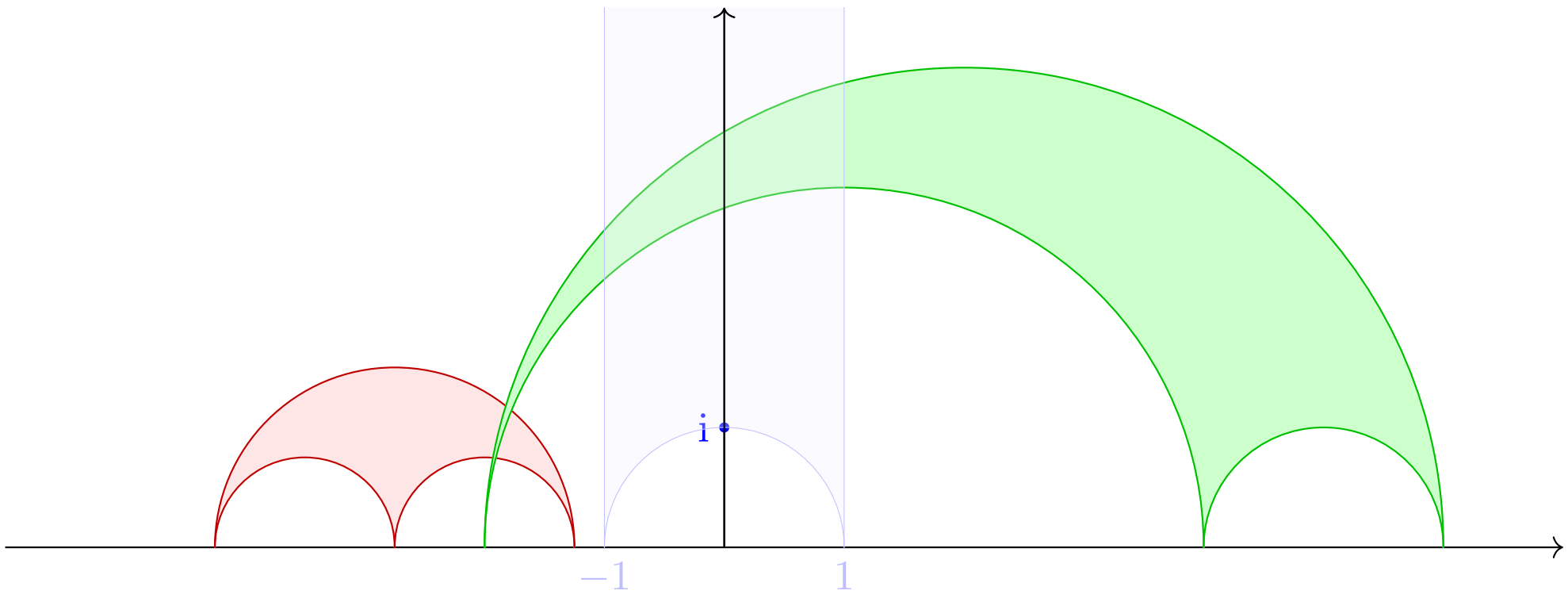
\begin{figure}[h]\centering
\begin{tikzpicture}
\draw[blue!25] (-1,0) node[below]{$-1$} (1,0) node[below]{$1$};
\draw[->] (-6,0)--(7,0);
\draw[->] (0,0)--(0,4.5);
\clip (-6,0) rectangle (7,4.5);
\filldraw[blue] (0,1) circle(1pt) node[left]{$\i$};
\filldraw[red!10] (-1.25,0) arc(0:180:1.5) arc(180:0:0.75) arc(180:0:0.75);
\draw[red!75!black] (-2.75,0) circle(1.5);
\draw[red!75!black] (-2,0) circle(0.75);
\draw[red!75!black] (-3.5,0) circle(0.75);
\filldraw[green!20] (6,0) arc(0:180:4) arc(180:0:3) arc(180:0:1);
\draw[green!75!black] (2,0) circle(4);
\draw[green!75!black] (1,0) circle(3);
\draw[green!75!black] (5,0) circle(1);
\filldraw[blue!5, opacity=0.3] (-1,5)--(-1,0) arc(180:0:1) -- (1,5);
\draw[blue!25,ultra thin] (0,0) circle(1);
\draw[blue!25, ultra thin] (1,0) -- (1,5) (-1,0)--(-1,5);
\draw[->] (0,0)--(0,4.5);
\end{tikzpicture}
\caption{All zero angle triangles have the same hyperbolic area.}
\end{figure}

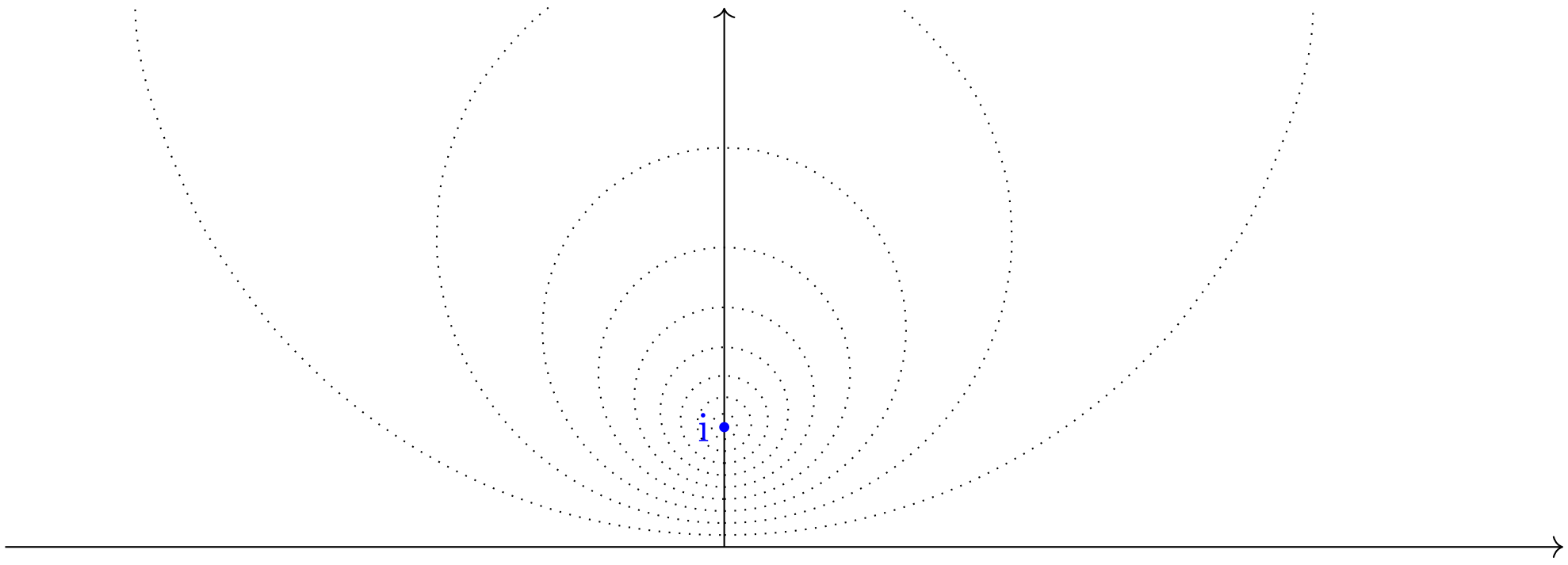
\begin{figure}[h]\centering
\begin{tikzpicture}
\draw[->] (-6,0)--(7,0);
\draw[->] (0,0)--(0,4.5);
\clip (-6,0) rectangle (7,4.5);
\filldraw[blue] (0,1) circle(1pt) node[left]{$\i$};
\foreach \y in {0.1,0.2,0.3,0.4, 0.5, 0.6,0.7,0.8,0.9} {
	\draw[domain=0:180, samples=70, smooth, dotted, variable=\t] plot( {( -cos(\t)*sin(\t)*\y*\y + sin(\t)*cos(\t)  )/(sin(\t)*sin(\t) *\y*\y + cos(\t)*cos(\t) )},{ (  cos(\t)*cos(\t)*\y + sin(\t)*sin(\t)*\y  )/(sin(\t)*sin(\t) *\y*\y + cos(\t)*cos(\t) )}  );
}
\end{tikzpicture}
\caption{Equisets of zonal functions (the $\operatorname{St}_\i$-orbits of $\i y$) are hyperbolic circles}
\end{figure}

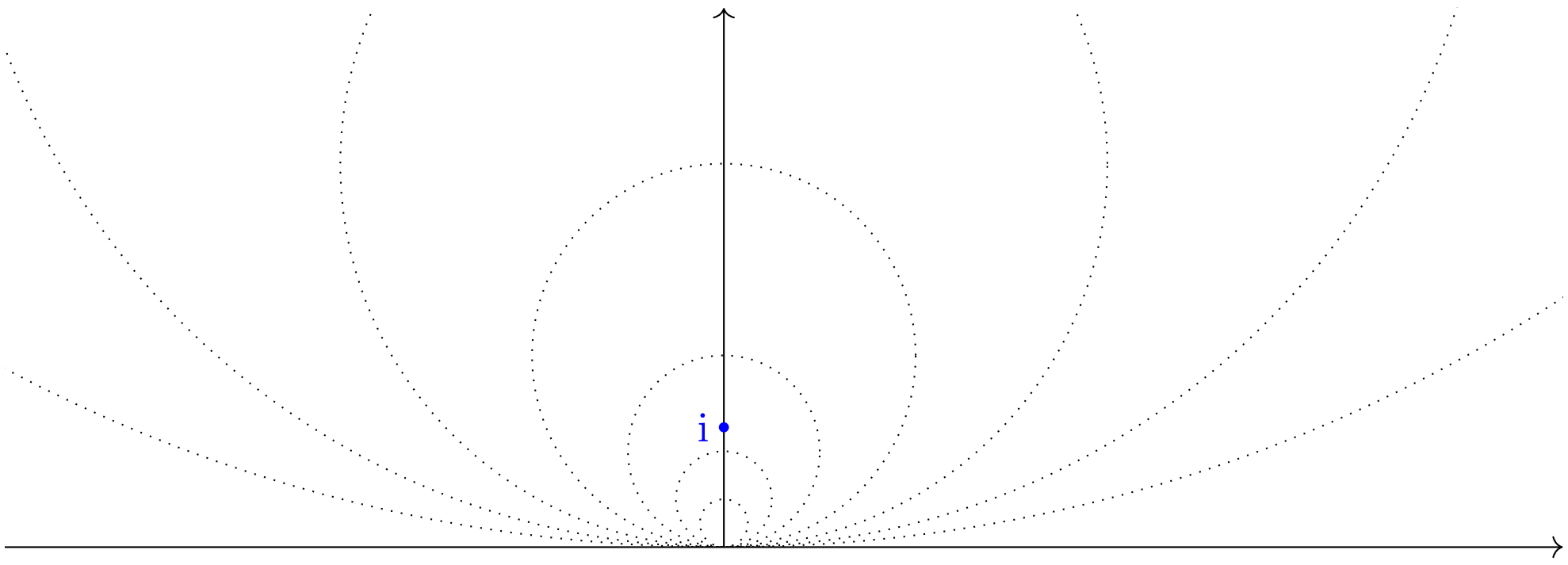
\begin{figure}[h]\centering
\begin{tikzpicture}
\draw[->] (-6,0)--(7,0);
\draw[->] (0,0)--(0,4.5);
\clip (-6,0) rectangle (7,4.5);
\filldraw[blue] (0,1) circle(1pt) node[left]{$\i$};
\foreach \r in {0.1,0.2, 0.4, 0.8, 1.6, 3.2, 6.4}  {
    \draw[dotted]  (0,{2*\r}) circle({2*\r});
}
\end{tikzpicture}
\caption{Equisets of the Poisson kernel $P(z,0)$ are horocycles at $0$}\label{fig4}
\end{figure}

We fix this measure on $\C_+$. Thus for any function $f \in \mathrm L^1(\C_+)$ integrable with respect to this measure the identity
\begin{equation}
     \int_{\C_+} f(x+\i y) \frac{\d x \wedge\! \d y}{y^2} = \int_{\C_+} f(A\bullet (x+\i y)) \frac{\d x \wedge\! \d y}{y^2}
\end{equation}
holds true. Therefore the translations
\begin{equation}
     T_A f (z) = f(A^{-1} \bullet z)  
\end{equation}
provide a unitary representation $ T_{(\cdot)} : \SL_2(\R) \to \mathcal L(\mathrm L^2(\C_+))$ of the group $\SL_2(\R)$ on the Hilbert space  $\mathrm L^2(\C_+)$. As the group is unimodular and of type~I, the group Fourier transform decomposes this representation into a direct integral of irreducibles. We collect the main results; for details we refer to \cite{Lang,Terras,HelgasonGGA}.

\subsection{Principal series representations and Plancherel's theorem}

We first describe some particular unitary representations of $\SL_2(\R)$, the (even) principal series representations
\begin{equation}
     \bpi_{\lambda}(A) \in \mathcal L(\mathrm L^2(\R))
\end{equation}
acting on square integrable functions on the real line and for spectral parameter $\lambda\in\R$. They are given by
\begin{equation}
    \bpi_\lambda(A) \varphi (t)  = |a-c t|^{-1+\i\lambda} \varphi \left( \frac{d t-b}{a-c t}\right),
    \qquad A = \begin{bmatrix} a&b\\c&d \end{bmatrix} \in \SL_2(\R),
\end{equation}
and thus by 
\begin{equation} 
\bpi_\lambda(A)\varphi(t) = j(A^{-1},t)\varphi(A^{-1}\bullet t),\qquad\quad  j(A,t)=|ct+d|^{-1+\i\lambda}.
\end{equation} 
These representations are unitary as $|ct+d|^{-2}\d t$ is the derivative of $t\mapsto A\bullet t$, factor through $\operatorname{PSL}_2(\R)$, and satisfy $\bpi_\lambda\simeq\bpi_{-\lambda}$. The odd principal series and the discrete series have no $\operatorname{St}_\i$-invariant vectors and are thus not visible from $\C_+$; the complementary series and the trivial representation are invisible to the Plancherel measure. Hence $\widehat G_{\C_+}\simeq(0,\infty)$.

These representations give rise to the Fourier transform of integrable functions $f : \C_+ \to \C$. We define 
for $f\in\mathrm L^1(\C_+)$ 
\begin{equation}
    \widehat f(\lambda) := \int_{\SL_2(\R)}  f(A\bullet\i) \bpi_\lambda(A)^* \d A  \in \mathcal L(\mathrm L^2(\R)).
\end{equation}
As $f$ is defined on a homogeneous space the formula simplifies by averaging over the stabiliser subgroup $\operatorname{St}_\i$. This gives
\begin{equation}
  \widehat f(\lambda)  = \int_{\operatorname{St}_\i}   \int_{\SL_2(\R)}  f((AB^{-1})\bullet\i)  \bpi_\lambda(A)^*  \d A\d B
  =   \int_{\SL_2(\R)}  f(A\bullet\i)   \int_{\operatorname{St}_\i} \bpi_\lambda(AB)^*  \d B\d A 
\end{equation}
and therefore, as $\bpi_\lambda(AB)^*=\bpi_\lambda(B)^*\bpi_\lambda(A)^*$,
\begin{equation}
    \widehat f(\lambda) \varphi = P_\lambda \widehat f(\lambda) \varphi
\end{equation}
with the projector
\begin{equation}
   (P_\lambda\varphi)(t) = \int_{\operatorname{St}_\i} (\bpi_\lambda(B)^*\varphi )(t)\d B = \frac1{2\pi} \int_0^{2\pi} |\cos\theta -t \sin\theta|^{-1+\i\lambda} \varphi \left( \frac{ t\cos\theta+\sin\theta}{\cos\theta- t\sin\theta}\right) \d \theta .
\end{equation}
It is of rank one and a normalised $\operatorname{St}_\i$-invariant vector is
\begin{equation}
	u_\lambda(t) = \frac1{\sqrt\pi}\,(1+t^2)^{\frac{-1+\i\lambda}2},\qquad P_\lambda\varphi = \spro{\varphi}{u_\lambda}_{\mathrm L^2(\R)}\, u_\lambda .
\end{equation}
The associated spherical function is a Legendre (conical) function of the hyperbolic distance,
\begin{equation}
	\Phi_\lambda(z) = \spro{u_\lambda}{\bpi_\lambda(A)u_\lambda} = P_{-\frac12+\frac{\i\lambda}2}\big(\cosh d(z,\i)\big),\qquad z=A\bullet\i,
\end{equation}
which is an eigenfunction of the hyperbolic Laplacian $\Delta = y^2(\partial_x^2+\partial_y^2)$ with eigenvalue $ -\frac{1+\lambda^2}4$. It has the Harish-Chandra (Poisson integral) representation
\begin{equation}
	\Phi_\lambda(x+\i y) = \frac1\pi\int_\R \bigg(\frac{y(1+t^2)}{(x-t)^2+y^2}\bigg)^{\frac{1+\i\lambda}2}\frac{\d t}{1+t^2}.
\end{equation}
This is an average of powers of the (normalised) Poisson kernel and direct analogue of the Herglotz wave functions on $\R^d$. The level sets of the Poisson kernel are the horocycles of Figure~\ref{fig4}. For $\lambda\to\infty$ and $\varrho=d(z,\i)>0$ fixed, the spherical functions satisfy the asymptotic relation
\begin{equation}\label{eq:Phi-asymp}
	\Phi_\lambda(z) = \bigg(\frac{4}{\pi\lambda\sinh\varrho}\bigg)^{1/2}\Big(\cos\Big(\frac{\lambda\varrho}2-\frac\pi4\Big)+o(1)\Big).
\end{equation}
With all this in place, we state the Plancherel theorem for the group Fourier transform. We normalise the Haar measure of $\SL_2(\R)$ such that \begin{equation} 
\int_{\SL_2(\R)}f(A\bullet\i)\d A = \int_{\C_+}f(x+\i y)\,\frac{\d x\wedge\d y}{y^2} 
\end{equation}
 holds true. 

\begin{thm}[Plancherel]
For $f\in\mathrm L^1(\C_+)\cap\mathrm L^2(\C_+)$
\begin{equation}
     \|f\|_{\mathrm L^2(\C_+)}^2 = \int_0^\infty \| \widehat f(\lambda) \|_{\mathrm{HS}}^2\, \frac{\lambda}{8\pi}\tanh\frac{\pi\lambda}2 \d\lambda .
\end{equation}
\end{thm}

\begin{rem}[The $c$-function]\label{rem:cfunction}
For fixed $\lambda>0$ and $\varrho=d(z,\i)\to\infty$ one has 
\begin{equation}
	\Phi_\lambda(z) = 2\Re\Big( c(\lambda)\,\mathrm e^{\frac{(\i\lambda-1)\varrho}2}\Big) + o\big(\mathrm e^{-\varrho/2}\big),\qquad 
	c(\lambda) = \frac{\Gamma(\frac{\i\lambda}2)}{\sqrt\pi\,\Gamma(\frac{1+\i\lambda}2)},
\end{equation}
and the Plancherel density is $\frac\lambda{8\pi}\tanh\frac{\pi\lambda}2 = \frac{1}{4\pi^2}|c(\lambda)|^{-2}$, in accordance with Harish-Chandra's general formula. In particular $|\Phi_\lambda|^2\sinh\varrho$ is not integrable, i.e., $\Phi_\lambda\notin\mathrm L^2(\C_+)$; the representation spaces $\H_\lambda$ of Section~\ref{sec:rkhs} consist of bounded continuous functions which are not square integrable.
\end{rem}

\begin{ex}[The spherical function for $\lambda=0$]
For $\lambda=0$ the Legendre function reduces to a complete elliptic integral,
\begin{equation}
	\Phi_0(z) = P_{-\frac12}(\cosh\varrho) = \frac{2}{\pi\cosh\frac\varrho2}\;\mathrm K\Big(\tanh\frac\varrho2\Big),\qquad 
	\mathrm K(k)=\int_0^{\pi/2}\frac{\d\theta}{\sqrt{1-k^2\sin^2\theta}},
\end{equation}
with $\varrho=d(z,\i)$, and 
\begin{equation}
\Phi_0(z) = \frac2\pi\,\mathrm e^{-\varrho/2}\big(\varrho+2\log2\big)\,(1+o(1)) \qquad\text{ as }\quad \varrho\to\infty.
\end{equation}
As $\big|P(z,t)^{\frac{1+\i\lambda}2}\big| = P(z,t)^{\frac12}$ for the normalised Poisson kernel $P(z,t)=\frac{y(1+t^2)}{(x-t)^2+y^2}$, the Harish-Chandra representation of $\Phi_\lambda$ gives
\begin{equation}
	|\Phi_\lambda(z)|\le\Phi_0(z),\qquad \lambda\in\R .
\end{equation}
Consequently $\Phi_\lambda\in\mathrm L^p(\C_+)$ for all $p>2$, uniformly in $\lambda$.
\end{ex}

\begin{ex}[An explicit radial family]\label{ex:fa}
For $a>\frac12$ let 
\begin{equation}
	f_a(z) = \bigg(\frac{4y}{|z+\i|^2}\bigg)^a = \bigg(\frac{2}{1+\cosh d(z,\i)}\bigg)^a = \operatorname{sech}^{2a}\frac{d(z,\i)}2 ,
\end{equation}
which in the disk model of Section~\ref{sec:disk} is simply $(1-|w|^2)^a$. Then $f_a\in\mathrm L^2(\C_+)$ and satisfies $f_a\in\mathrm L^1(\C_+)$ for $a>1$, $f_a(\i)=1$, $\|f_a\|_2^2 = \frac{4\pi}{2a-1}$ together with
\begin{equation}
\begin{split}\label{eq:5.26}
	\mathcal Sf_a(\lambda)& = \int_{\C_+} f_a(x+\i y)\Phi_\lambda(x+\i y)\frac{\d x\wedge\d y}{y^2} \\
	&= \frac{4\pi\,\big|\Gamma\big(a-\frac12+\frac{\i\lambda}2\big)\big|^2}{\Gamma(a)^2}
	\sim \frac{8\pi^2}{\Gamma(a)^2}\Big(\frac\lambda2\Big)^{2a-2}\mathrm e^{-\pi\lambda/2},\qquad\lambda\to\infty .
\end{split}
\end{equation}
For $a>1$ the functions $f_a$ are admissible windows.

Equation~\eqref{eq:5.26} can be checked more easily in the disk model of Section~\ref{sec:disk}. Using the representation 
\begin{equation}
\Phi^{\mathbb D}_s(w)=(1-t)^{1-s}{}_2\mathrm F_1(1-s,1-s;1;t)
\end{equation}
with $t=|w|^2$ we obtain
\begin{equation}
	\mathcal Sf_a = 4\pi\int_0^1(1-t)^{a-s-1}\,{}_2\mathrm F_1(1-s,1-s;1;t)\d t = 4\pi\,\frac{\Gamma(a-s)\Gamma(a+s-1)}{\Gamma(a)^2},\qquad s=\tfrac{1+\i\lambda}2,
\end{equation}
by the Euler-type integral
\begin{equation}
	\int_0^1 t^{\gamma-1}(1-t)^{\varrho-1}{}_2\mathrm F_1(\alpha,\beta;\gamma;t)\d t = \frac{\Gamma(\gamma)\Gamma(\varrho)\Gamma(\gamma+\varrho-\alpha-\beta)}{\Gamma(\gamma+\varrho-\alpha)\Gamma(\gamma+\varrho-\beta)}.
\end{equation}
\end{ex}

\begin{ex}[Heat kernel window]\label{ex:heat}
The heat kernel of $\Delta=y^2(\partial_x^2+\partial_y^2)$ is the zonal function $p_t(z) = \mathfrak p_t(d(z,\i))$ given by McKean's formula
\begin{equation}
	\mathfrak p_t(\varrho) = \frac{\sqrt2\,\mathrm e^{-t/4}}{(4\pi t)^{3/2}}\int_\varrho^\infty \frac{u\,\mathrm e^{-u^2/4t}}{\sqrt{\cosh u-\cosh\varrho}}\d u .
\end{equation}
It is positive, satisfies $\int p_t=1$ and $\mathcal Sp_t(\lambda) = \mathrm e^{-t(1+\lambda^2)/4}$. 
Thus $p_t$ is an admissible window with explicit spherical transform. Smaller $t$ give better spatial localisation as already seen for the heat kernel windows on spheres in Section~\ref{sec:spheres}.
\end{ex}

\subsection{Phase space} The group Fourier transform combined with the principal series representations of $\SL_2(\R)$ allow us to characterise a non-commutative phase space transform for the complex upper half-plane $\C_+$. The basic objects for our considerations are 

\begin{enumerate}
\item {\bfseries translations} given by the group, $f\longmapsto T_A f$; 
\item {\bfseries modulations} in terms of the spherical functions, $f \longmapsto M_\lambda f = \Phi_\lambda f$, $\lambda>0$.
\end{enumerate}
For a radial window $\psi(z)=\psi_0(\cosh d(z,\i))$ and writing $\Phi_\lambda(z)=\phi_\lambda(\cosh d(z,\i))$, the transform of Section~\ref{sec:phasespace} becomes
\begin{equation}
	\mathscr W_\psi f(z,\lambda) = \int_{\C_+} f(w)\,\phi_\lambda\big(\cosh d(z,w)\big)\,\psi_0\big(\cosh d(z,w)\big)\frac{\d u\wedge\d v}{v^2},\qquad w=u+\i v,
\end{equation}
as $d(A^{-1}\bullet w,\i)=d(w,z)$ for $z=A\bullet\i$. For radial $f$ this is a windowed transform on the Jacobi hypergroup, a particular Chébli--Trimèche hypergroup. For windowed transforms on these hypergroups see \cite{MaalaouiTrimeche}. The weight $\rho_\psi(\lambda)$ of Theorem~\ref{thm:weighted} decays like $\lambda^{-1}$, see Proposition~\ref{prop:weight-decay} below.

\begin{prop}[Decay of the weight]\label{prop:weight-decay}
Let $\psi$ be an admissible window, and write $\psi(\varrho)$ and $\Phi_\lambda(\varrho)$ for the profiles of $\psi$ and $\Phi_\lambda$ as functions of $\varrho=d(z,\i)$. Then
\begin{equation}
	\rho_\psi(\lambda) = 2\pi\int_0^\infty|\psi(\varrho)|^2\,\Phi_\lambda(\varrho)^2\sinh\varrho\d\varrho = \frac4\lambda\int_0^\infty|\psi(\varrho)|^2\d\varrho+o(\lambda^{-1}),\qquad\lambda\to\infty .
\end{equation}
\end{prop}

The proposition is the hyperbolic analogue of $\rho_\psi(\lambda)\sim\frac2\lambda\int_0^\infty|\psi(r)|^2\d r$ on $\R^2$, which is \eqref{eq:rho-euclid} for $d=2$.
\begin{proof}
In geodesic polar coordinates around $\i$ the invariant measure is $\sinh\varrho\d\varrho\d\theta$, $\theta\in[0,2\pi)$, so that $\|\psi\|_2^2=2\pi\int_0^\infty|\psi(\varrho)|^2\sinh\varrho\d\varrho$. As $\sinh\varrho=2\sinh\frac\varrho2\cosh\frac\varrho2\ge\cosh\frac\varrho2$ for $\varrho\ge\varrho_0:=2\operatorname{arsinh}\frac12$ and $\cosh\frac{\varrho_0}2=\frac{\sqrt5}2$, splitting the integral at $\varrho_0$ gives
\begin{equation}\label{eq:window-decay}
	\int_0^\infty|\psi(\varrho)|^2\cosh\frac\varrho2\d\varrho\le\frac{\sqrt5}2\,\varrho_0\,\|\psi\|_\infty^2+\frac1{2\pi}\|\psi\|_2^2<\infty .
\end{equation}
Here $\psi\in\mathrm L^\infty$ is needed near $\varrho=0$, where the weight $\sinh\varrho$ vanishes, and $\psi\in\mathrm L^2$ controls the tail.
To prove the asymptotic formula, we use the Mehler--Dirichlet representation \cite[\S 3.2]{Terras}
\begin{equation}\label{eq:mehler}
	\Phi_\lambda(\varrho) = \frac{\sqrt2}\pi\int_0^\varrho\frac{\cos(\tau t)}{\sqrt{\cosh\varrho-\cosh t}}\d t,\qquad \tau=\frac\lambda2,\quad\varrho>0,
\end{equation}
and proceed in two steps.
\emph{Step 1: a uniform bound.} First, we show
\begin{equation}\label{eq:Phi-unif}
	|\Phi_\lambda(\varrho)|\le\frac8\pi\Big(\lambda\sinh\frac\varrho2\Big)^{-1/2},\qquad \lambda>0,\ \varrho>0 .
\end{equation}
Let $f(t)=(\cosh\varrho-\cosh t)^{-1/2}$. It is non-negative and increasing on $[0,\varrho)$. Since
\begin{equation}
	\cosh\varrho-\cosh t=2\sinh\tfrac{\varrho+t}2\sinh\tfrac{\varrho-t}2\ge\sinh\tfrac\varrho2\,(\varrho-t),\qquad0\le t<\varrho,
\end{equation}
we have $f(t)\le(\sinh\frac\varrho2)^{-1/2}(\varrho-t)^{-1/2}$. Let $\delta=\min\{\varrho,\tau^{-1}\}$. Then
\begin{equation}
	\int_{\varrho-\delta}^\varrho f(t)\d t\le2\Big(\frac{\delta}{\sinh\frac\varrho2}\Big)^{1/2}\le2\Big(\tau\sinh\frac\varrho2\Big)^{-1/2}.
\end{equation}
If $\delta<\varrho$, the second mean value theorem gives $\xi\in[0,\varrho-\delta]$ with
\begin{equation}
	\Big|\int_0^{\varrho-\delta}\cos(\tau t)f(t)\d t\Big| = f(\varrho-\delta)\,\Big|\int_\xi^{\varrho-\delta}\cos(\tau t)\d t\Big|\le\frac2\tau\Big(\delta\sinh\frac\varrho2\Big)^{-1/2}=2\Big(\tau\sinh\frac\varrho2\Big)^{-1/2}.
\end{equation}
Together with $\tau=\lambda/2$ this gives \eqref{eq:Phi-unif}. As $\sinh\varrho=2\sinh\frac\varrho2\cosh\frac\varrho2$, it follows that
\begin{equation}\label{eq:majorant}
	\lambda\,\Phi_\lambda(\varrho)^2\sinh\varrho\le\frac{128}{\pi^2}\cosh\frac\varrho2,\qquad\lambda>0,\ \varrho>0 .
\end{equation}
\emph{Step 2: the limit.} By \eqref{eq:Phi-asymp},
\begin{equation}
	\lambda\,\Phi_\lambda(\varrho)^2\sinh\varrho = \frac4\pi\cos^2\Big(\frac{\lambda\varrho}2-\frac\pi4\Big)+r_\lambda(\varrho),\qquad r_\lambda(\varrho)\to0\ \text{ for every }\varrho>0 .
\end{equation}
By \eqref{eq:majorant}, $|r_\lambda(\varrho)|\le\frac{128}{\pi^2}\cosh\frac\varrho2+\frac4\pi$. With $2\cos^2(\frac{\lambda\varrho}2-\frac\pi4)=1+\sin(\lambda\varrho)$ we obtain
\begin{equation}
	\lambda\rho_\psi(\lambda) = 4\int_0^\infty|\psi(\varrho)|^2\d\varrho+4\int_0^\infty|\psi(\varrho)|^2\sin(\lambda\varrho)\d\varrho+2\pi\int_0^\infty|\psi(\varrho)|^2r_\lambda(\varrho)\d\varrho .
\end{equation}
As $|\psi|^2\in\mathrm L^1(0,\infty)$ by \eqref{eq:window-decay}, the second term tends to zero by the Riemann--Lebesgue lemma. The third term tends to zero by dominated convergence using $|\psi(\varrho)|^2\big(\frac{128}{\pi^2}\cosh\frac\varrho2+\frac4\pi\big)$ as majorant due to \eqref{eq:window-decay}.
\end{proof}

\section{The complex unit disk}\label{sec:disk}
We rephrase some of the results from the previous section for the disk model 
\begin{equation} 
\mathbb D=\{w\in\C\mid|w|<1\}
\end{equation} 
with metric $4|\d w|^2/(1-|w|^2)^2$. The Cayley transform $z\mapsto w=\frac{z-\i}{z+\i}$ maps $\C_+$ isometrically onto $\mathbb D$ mapping in particular $\i$ to $x_\circ=0$. Furthermore $\cosh d(0,w) = \frac{1+|w|^2}{1-|w|^2}$. 
Radial eigenfunctions of the Laplacian 
\begin{equation} 
\Delta_{\mathbb D}=\frac14(1-|w|^2)^2(\partial_u^2+\partial_v^2)
\end{equation}
in the disk model are given in terms of the Legendre functions
\begin{equation}
    \Phi_s^{\mathbb D}(w) = P_{s-1}\bigg(\frac{1+|w|^2}{1-|w|^2}\bigg),\qquad -\Delta_{\mathbb D}\Phi_s^{\mathbb D} = s(1-s)\,\Phi_s^{\mathbb D}.
\end{equation}
They are related to the spherical functions in Section~\ref{sec:halfplane} by $\Phi^{\mathbb D}_s\big(\frac{z-\i}{z+\i}\big) = \Phi_\lambda(z)$ for $s=\frac{1+\i\lambda}2$; the eigenvalue $s(1-s)=\frac{1+\lambda^2}4$ should not be confused with the spectral parameter $\lambda$. The Plancherel measure is supported on $s\in\frac12+\i\R$, i.e., on eigenvalues $s(1-s)\ge\frac14$. The Legendre functions are given in terms of hypergeometric functions
\begin{equation}
\begin{split}
    P_{s-1}(1-2\zeta) &=  {}_2 \mathrm F_1 (1-s,s;1; \zeta) = \sum_{n=0}^\infty\frac{ (1-s)_n (s)_n }{(n!)^2}  \zeta^n\\
    &= \sum_{n=0}^\infty \frac{\prod_{j=1}^n \big(s(1-s)+j(j-1)\big)}{(n!)^2}\,\zeta^n ,\qquad |\zeta|<1,
\end{split}
\end{equation} 
with coefficients directly related to the eigenvalue $s(1-s)$. As $\frac{1+|w|^2}{1-|w|^2} = 1-2\zeta$ for $\zeta = -\frac{|w|^2}{1-|w|^2}$, this series represents $\Phi^{\mathbb D}_s(w)$ only for $|w|^2<\frac12$. Pfaff's transformation gives a representation valid on all of $\mathbb D$,
\begin{equation}
	\Phi^{\mathbb D}_s(w) = (1-|w|^2)^{1-s}\,{}_2\mathrm F_1\big(1-s,1-s;1;|w|^2\big).
\end{equation}

\subsection{The Poisson transform model of $\H_s$}
Let $P(w,b) = \frac{1-|w|^2}{|w-b|^2}$, $b\in\partial\mathbb D$, be the Poisson kernel and $\d b$ the normalised arc length measure on $\partial\mathbb D$. The Harish-Chandra formula in the disk model
\begin{equation} 
	\Phi_s^{\mathbb D}(w) = \int_{\partial\mathbb D}P(w,b)^s\d b, \qquad w\in\mathbb D,
\end{equation} 
and more generally for $s\in\frac12+\i\R$ the identity
\begin{equation}\label{eq:poisson-kernel-identity}
	\int_{\partial\mathbb D} P(z,b)^{s}\,P(w,b)^{1-s}\d b = \Phi^{\mathbb D}_s\big(d(z,w)\big),\qquad z,w\in\mathbb D,
\end{equation}
where we write $\Phi^{\mathbb D}_s(\varrho)$ for $P_{s-1}(\cosh\varrho)$, are analogues of 
\begin{equation}
\int_{\mathbb S^{d-1}}\mathrm e^{\i\lambda x\cdot\omega}\overline{\mathrm e^{\i\lambda y\cdot\omega}}\d\omega=\Phi_\lambda(x-y)
\end{equation} 
in the Herglotz model of Section~\ref{sec:euclid}. The functions $P(\cdot,b)^s$ are used as modulations in \cite{IonescuTira}.

\begin{prop}\label{prop:poisson-model}
Let $s\in\frac12+\i\R$, $s\ne\frac12$. The Poisson transform
\begin{equation}
	\mathcal P_s : \mathrm L^2(\partial\mathbb D,\d b)\longto\H_s,\qquad \mathcal P_sa(w) = \int_{\partial\mathbb D}P(w,b)^s a(b)\d b,
\end{equation}
is unitary onto the reproducing kernel Hilbert space $\H_s$ of Section~\ref{sec:rkhs}. It maps $P(g\bullet0,\cdot)^{1-s}$ to $L_g\Phi_s^{\mathbb D}$, the constant $1$ to $\Phi^{\mathbb D}_s$, and the orthonormal basis $b\mapsto b^n$, $n\in\Z$, to the orthonormal basis of $\H_s$
\begin{equation}
	v_n(r\mathrm e^{\i\theta}) = \frac{(s)_{|n|}}{|n|!}\,(1-r^2)^s\,r^{|n|}\,{}_2\mathrm F_1\big(s,s+|n|;|n|+1;r^2\big)\,\mathrm e^{\i n\theta},
\end{equation}
on which rotations $w\mapsto\mathrm e^{\i\alpha}w$ act diagonally by $L_{k_\alpha}v_n = \mathrm e^{-\i n\alpha}v_n$.
\end{prop}
\begin{proof}
By \eqref{eq:poisson-kernel-identity}, 
\begin{equation}
\mathcal P_s\big(P(g\bullet0,\cdot)^{1-s}\big)(w) = \Phi^{\mathbb D}_s(d(w,g\bullet0)) = L_g\Phi^{\mathbb D}_s(w),
\end{equation} 
and as $\overline{P^{1-s}}=P^{s}$ and $\Phi_s^{\mathbb D}$ is real we conclude
\begin{equation}
	\spro{P(g_1\bullet0,\cdot)^{1-s}}{P(g_2\bullet0,\cdot)^{1-s}}_{\mathrm L^2(\partial\mathbb D)} = \Phi^{\mathbb D}_s\big(d(g_1\bullet0,g_2\bullet0)\big) = \spro{L_{g_1}\Phi_s^{\mathbb D}}{L_{g_2}\Phi_s^{\mathbb D}}_s .
\end{equation}
Hence $\mathcal P_s$ is isometric on $\spann\{P(z,\cdot)^{1-s}\mid z\in\mathbb D\}$, which is dense in $\mathrm L^2(\partial\mathbb D)$ by injectivity of the Poisson transform for $s\in\frac12+\i\R$, see \cite{HelgasonGGA}. The formula for $v_n$ follows by expanding 
\begin{equation} 
P(w,b)^s = (1-r^2)^s(1-w\bar b)^{-s}(1-\bar wb)^{-s}
\end{equation} 
in binomial series and integrating term by term; for $n=0$ Euler's transformation gives back the representation $(1-r^2)^{1-s}{}_2\mathrm F_1(1-s,1-s;1;r^2)$.
\end{proof}

In this model the group Fourier transform becomes the \emph{Helgason--Fourier transform}. For $f\in\mathrm L^1(\mathbb D)$ and $a\in\mathrm L^2(\partial\mathbb D)$ the explicit formula of Section~\ref{sec:rkhs} gives 
\begin{equation}
\langle w^f_s,\mathcal P_sa\rangle = \int_{\mathbb D} f\,\mathcal P_sa\d w = \int_{\partial\mathbb D}\mathscr Hf(s,b)\,a(b)\d b
\end{equation} 
with
\begin{equation}
	\mathscr Hf(s,b) = \int_{\mathbb D}f(w)\,P(w,b)^s\d w ,
\end{equation}
(this differs from the normalisation in \cite{HelgasonGGA,IonescuTira} by $s\leftrightarrow1-s$, i.e., $\lambda\leftrightarrow-\lambda$). Hence $\|w^f_s\| = \|\mathscr Hf(s,\cdot)\|_{\mathrm L^2(\partial\mathbb D)}$, and the Plancherel theorem of Section~\ref{sec:halfplane} reads
\begin{equation}
	\|f\|_{\mathrm L^2(\mathbb D)}^2 = \int_0^\infty\big\|\mathscr Hf\big(\tfrac{1+\i\lambda}2,\cdot\big)\big\|^2_{\mathrm L^2(\partial\mathbb D)}\,\frac\lambda{8\pi}\tanh\frac{\pi\lambda}2\d\lambda .
\end{equation}

\begin{ex}[A non-radial example]
For $a>\frac12$ let $f(w) = (1-|w|^2)^a\,w$. Expanding the Poisson kernel as in the proof of Proposition~\ref{prop:poisson-model} only the term $n=1$ contributes, and the Euler-type integral of Example~\ref{ex:fa} gives
\begin{equation}
	\mathscr Hf(s,b) = 4\pi\,s\,\frac{\Gamma(a+s-1)\,\Gamma(a-s)}{\Gamma(a)\,\Gamma(a+1)}\;b .
\end{equation}
With $|s|^2=\frac{1+\lambda^2}4$ and $\|f\|_2^2 = \frac{2\pi}{a(2a-1)}$ the Plancherel identity can be checked directly. 
\end{ex}

\begin{ex}[Phase space transform in the Poisson model]
Let $\psi$ be an admissible window and $T_z\psi = \psi(d(\cdot,z))$ its translate (writing $\psi$ also for its profile). The vector-valued transform of Section~\ref{sec:vector} becomes a localised Helgason Fourier transform, the case $n=1$ of the windowed Helgason--Fourier transform of \cite{IonescuTira} (see Remark~\ref{rem:ionescu-tira}),
\begin{equation}
	\mathscr V_\psi\varphi(z,s) \;\widehat=\; \mathscr H\big(\varphi\cdot T_z\psi\big)(s,\cdot)\in\mathrm L^2(\partial\mathbb D),
\end{equation}
and Proposition~\ref{prop:vector}, or \cite[Theorem~3.1]{IonescuTira}, gives the Moyal identity
\begin{equation}
	\int_{\mathbb D}\int_0^\infty\big\|\mathscr H(\varphi\cdot T_z\psi)\big(\tfrac{1+\i\lambda}2,\cdot\big)\big\|^2_{\mathrm L^2(\partial\mathbb D)}\frac\lambda{8\pi}\tanh\frac{\pi\lambda}2\d\lambda\d z = \|\psi\|_2^2\|\varphi\|_2^2 .
\end{equation}
By \eqref{eq:poisson-kernel-identity} the scalar transform is
\begin{equation}
	\mathscr W_\psi\varphi(z,s) = \int_{\mathbb D}\varphi(w)\,\Phi^{\mathbb D}_s\big(d(z,w)\big)\psi\big(d(z,w)\big)\d w = \int_{\partial\mathbb D} P(z,b)^{1-s}\;\mathscr H\big(\varphi\cdot T_z\psi\big)(s,b)\d b .
\end{equation}
In \cite{IonescuTira} the translations are realised by the involutions $\sigma_z(w)=\frac{z-w}{1-\bar zw}$ and the invariant measure is normalised as $\d\mu = \frac1{4\pi}\d w$; for radial windows the choice of the automorphism mapping $0$ to $z$ does not matter, as $T_z\psi$ only depends on $d(\cdot,z)$. The formula above is the exact analogue of the representation of $\mathscr W_\psi$ as a phase-corrected spherical average of the short-time Fourier transform on $\R^d$ in Section~\ref{sec:euclid}: the boundary point $b\in\partial\mathbb D$ plays the role of the direction $\omega\in\mathbb S^{d-1}$, and $P(z,b)^{1-s}$ that of the plane wave $\mathrm e^{\i\lambda x\cdot\omega}$.
\end{ex}

\subsection{Examples for $\mathscr W_\psi$ and $\mathscr V_\psi$}
To compare the two transforms at a point $z\in\mathbb D$ it is convenient to move $z$ to the origin. Fix $h\in\operatorname{Aut}(\mathbb D)$ with $h(0)=z$, e.g.\ $h(u)=\frac{u+z}{1+\bar zu}$, and define the \emph{recentred} transform
\begin{equation}
	\mathscr V^\flat_\psi\varphi(z,s) := \mathscr H\big((L_{h^{-1}}\varphi)\cdot\psi\big)(s,\cdot)\in\mathrm L^2(\partial\mathbb D),\qquad (L_{h^{-1}}\varphi)(u)=\varphi(h(u)).
\end{equation}
It is well defined up to a rotation of $\partial\mathbb D$ (the choice of $h$).

\begin{lem}\label{lem:recentred}
For $F\in\mathrm L^1(\mathbb D)$ one has $\mathscr H(L_hF)(s,b) = P(z,b)^s\,\mathscr HF(s,h^{-1}\bullet b)$. Consequently
\begin{equation}
	\mathscr V_\psi\varphi(z,s)(b) = P(z,b)^s\,\mathscr V^\flat_\psi\varphi(z,s)(h^{-1}\bullet b),\qquad 
	\|\mathscr V^\flat_\psi\varphi(z,s)\|_{\mathrm L^2(\partial\mathbb D)} = \|\mathscr V_\psi\varphi(z,s)\|_{\mathrm L^2(\partial\mathbb D)},
\end{equation}
and
\begin{equation}
	\mathscr W_\psi\varphi(z,s) = \int_{\partial\mathbb D}\mathscr V^\flat_\psi\varphi(z,s)(b)\d b .
\end{equation}
\end{lem}
\begin{proof}
The first identity follows from $P(h\bullet w,b) = P(w,h^{-1}\bullet b)\,P(h\bullet0,b)$; 
the second from $\varphi\cdot T_z\psi = L_h\big((L_{h^{-1}}\varphi)\psi\big)$. The norms agree as $|P(z,b)^s|^2=P(z,b)$ is the Jacobian of $b\mapsto h^{-1}\bullet b$. Finally, substituting $w=h(u)$ and using $d(z,h(u))=d(0,u)$ and $\Phi^{\mathbb D}_s(u)=\int P(u,b)^s\d b$,
\begin{equation}
	\mathscr W_\psi\varphi(z,s) = \int_{\mathbb D}\varphi(h(u))\psi(u)\Phi^{\mathbb D}_s(u)\d u = \int_{\partial\mathbb D}\mathscr H\big((L_{h^{-1}}\varphi)\psi\big)(s,b)\d b . \qedhere
\end{equation}
\end{proof}

Seen from $z$, the scalar transform is thus the average over all boundary directions of the vector-valued one, i.e., its zeroth Fourier coefficient on $\partial\mathbb D$. This is the hyperbolic counterpart of the formula $\mathscr W_\psi\varphi(x,\lambda)=\int_{\mathbb S^1}\mathrm e^{\i\lambda x\cdot\omega}V_\psi\varphi(x,\frac{\lambda\omega}{2\pi})\d\omega$ of Section~\ref{sec:euclid}, the phase factor being absorbed by recentring. In the following examples $\psi=f_q$ with $f_q(w)=(1-|w|^2)^q$ from Example~\ref{ex:fa}, $q>1$, and $s=\frac{1+\i\lambda}2$.

\begin{ex}[A localised bump: no loss]\label{ex:WV-bump}
Let $\varphi=f_a(d(z_0,\cdot))$ be the bump of Example~\ref{ex:fa} centred at $z_0\in\mathbb D$, $a>\frac12$. Then $\varphi\cdot T_{z_0}\psi = f_{a+q}(d(z_0,\cdot))$ is radial about $z_0$, and
\begin{equation}
	\mathscr W_\psi\varphi(z_0,\lambda) = \frac{4\pi\,\big|\Gamma\big(a+q-\frac12+\frac{\i\lambda}2\big)\big|^2}{\Gamma(a+q)^2},\qquad 
	\mathscr V_\psi\varphi(z_0,s)(b) = P(z_0,b)^s\,\mathscr W_\psi\varphi(z_0,\lambda).
\end{equation}
Hence $\mathscr V^\flat_\psi\varphi(z_0,s)$ is constant and $|\mathscr W_\psi\varphi(z_0,\lambda)|=\|\mathscr V_\psi\varphi(z_0,s)\|$: at the centre of a radial bump the scalar transform loses nothing.
\end{ex}

\begin{ex}[First $K$-type: $\mathscr W_\psi$ is blind, $\mathscr V_\psi$ is not]\label{ex:WV-ktype}
Let $\varphi(w)=(1-|w|^2)^a\,w$, $a>\frac12$. By symmetry $\mathscr W_\psi\varphi(0,s)=0$ for all $s$, in accordance with Theorem~\ref{thm:weighted}(2), as all spherical means of $\varphi$ about $0$ vanish. On the other hand, the non-radial example above (with $a$ replaced by $a+q$) gives
\begin{equation}
	\mathscr V_\psi\varphi(0,s)(b) = c_{a+q}(s)\,b,\qquad c_\alpha(s) = 4\pi\,s\,\frac{\Gamma(\alpha+s-1)\,\Gamma(\alpha-s)}{\Gamma(\alpha)\,\Gamma(\alpha+1)},
\end{equation}
so $\|\mathscr V_\psi\varphi(0,s)\| = |c_{a+q}(s)|\ne0$. The vector-valued transform records the first $K$-type of $\varphi$ around $0$, which is invisible to $\mathscr W_\psi$ at that point.
\end{ex}

\begin{figure}[ht]\centering
\includegraphics[width=\textwidth]{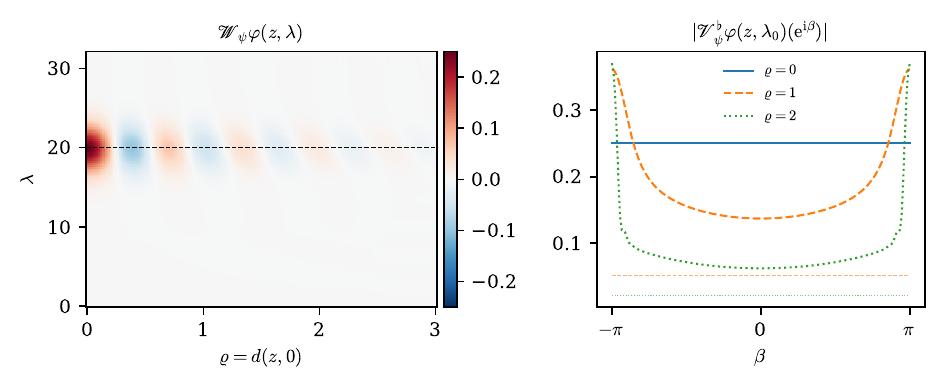}
\caption{Wave packet of Example~\ref{ex:WV-packet}. Left: $\mathscr W_\psi\varphi(z,\lambda)$ as a function of $\varrho=d(z,0)$ and $\lambda$ (dashed: $\lambda_0$). Right: $|\mathscr V^\flat_\psi\varphi(z,s_0)(\mathrm e^{\i\beta})|$ for $\varrho=0,1,2$; the thin horizontal lines are the values $|\mathscr W_\psi\varphi(z,\lambda_0)|$, i.e., the moduli of the means of $\mathscr V^\flat_\psi\varphi(z,s_0)$ over $\partial\mathbb D$.}
\label{fig:wavepacket}
\end{figure}

\begin{ex}[A wave packet]\label{ex:WV-packet}
Let $\varphi = \Phi^{\mathbb D}_{s_0}\,f_a$ with $s_0=\frac{1+\i\lambda_0}2$, a spherical wave of frequency $\lambda_0$ localised around $0$, and evaluate the transforms numerically for $\lambda_0=20$, $a=\frac34$, $q=\frac32$, see Figure~\ref{fig:wavepacket}.
\begin{enumerate}
\item $\mathscr W_\psi\varphi(z,\lambda)$ is radial in $z$ and concentrated near $\lambda=\lambda_0$ (the maximum over $\lambda$ is attained at $\lambda=20$ for $\varrho=d(z,0)\in\{0,1\}$ and at $19.75$ for $\varrho=2$). In $\varrho$ it oscillates like $\cos(\lambda_0\varrho/2-\pi/4)$, with sign changes at distance $2\pi/\lambda_0\approx0.31$.
\item The two transforms compare as follows at $\lambda=\lambda_0$:
\begin{center}
\begin{tabular}{c|ccc}
 $\varrho$ & $0$ & $1$ & $2$ \\ \hline
 $|\mathscr W_\psi\varphi(z,\lambda_0)|$ & $0.2501$ & $0.0511$ & $0.0212$ \\
 $\|\mathscr V_\psi\varphi(z,s_0)\|$ & $0.2501$ & $0.1932$ & $0.1009$
\end{tabular}
\end{center}
Away from the centre most of the energy is lost by averaging over directions. Computing $\mathscr W_\psi\varphi(z,\lambda_0)$ directly and as $\int\mathscr V^\flat_\psi\varphi(z,s_0)\d b$ gives agreement to six digits.
\item For $\varrho>0$ the recentred transform $|\mathscr V^\flat_\psi\varphi(z,s_0)(\mathrm e^{\i\beta})|$ (with $h(u)=\frac{u+z}{1+zu}$, $z=\tanh\frac\varrho2>0$) is concentrated at $\beta=\pi$, i.e., at the endpoint $b_-$ of the geodesic ray from $z$ through the centre $0$ of the packet, and the concentration sharpens with $\varrho$.
\end{enumerate}
Item (3) has a heuristic explanation. Near $z$, both terms of $\Phi_{s_0}^{\mathbb D}\approx2\Re\big(c(\lambda_0)\mathrm e^{(\i\lambda_0-1)d/2}\big)$ (Remark~\ref{rem:cfunction}) are, to first order, horocyclic waves $P(\cdot,b_-)^{s_0}$ and $P(\cdot,b_-)^{1-s_0}$ based at $b_-$. Their amplitude $\mathrm e^{-d/2}$ decays away from the centre, exactly like $|P(\cdot,b_-)^{s}| = P(\cdot,b_-)^{1/2}$. A horocyclic wave based at the opposite endpoint $b_+$ would have to grow away from the centre. In contrast to $\R^d$, where a localised spherical wave shows the two directions $\pm x/|x|$, the hyperbolic picture is one-sided.
\end{ex}

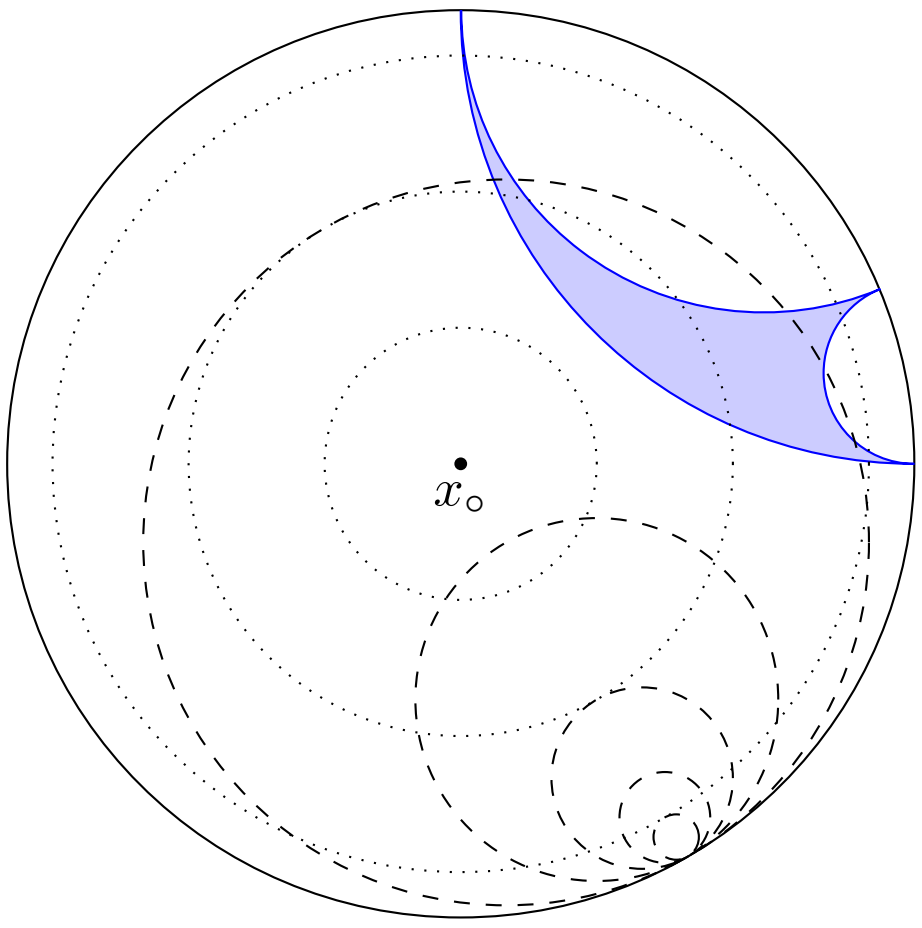
\begin{figure}\centering
\begin{tikzpicture}
\draw (0,0) circle(3);
\draw[blue] (90:3) ;
\draw[blue, fill=blue!20] (90:3) arc(180:270:3) arc(270:112:0.6) arc(292.7:180:2);
\filldraw(0,0) circle(1pt) node[below]{$x_\circ$};
\foreach \r in {0.3, 0.6, 0.9} {
	\draw[dotted] (0,0) circle(3*\r); 
}
\foreach \r in {0.05, 0.1, 0.2, 0.4, 0.8} {
	\draw[dashed] (300:{3*(1-\r)}) circle(3*\r); 
}
\end{tikzpicture}
\caption{Disk model with triangle, dotted lines for equisets of spherical functions and dashed lines for equisets of the Poisson kernel}
\end{figure}

\bibliographystyle{alpha}
\bibliography{HarmAna}

\end{document}